\documentclass[a4paper,11pt]{amsart}
\usepackage[a4paper,margin=1.15in]{geometry}
\usepackage{amsmath,amssymb,amsthm,mathtools}
\usepackage{enumitem}
\usepackage[hidelinks]{hyperref}
\hypersetup{pdftitle={Recursive Factorials and Addtorials: A Multiplicative Analogue of the Ordinary Generating Function}, pdfauthor={Patrick J. Burchell}}
\usepackage{booktabs}
\usepackage{array}
\newtheorem{theorem}{Theorem}[section]
\newtheorem{proposition}[theorem]{Proposition}
\newtheorem{lemma}[theorem]{Lemma}
\newtheorem{corollary}[theorem]{Corollary}
\theoremstyle{definition}
\newtheorem{definition}[theorem]{Definition}
\theoremstyle{remark}
\newtheorem{remark}[theorem]{Remark}
\newtheorem{example}[theorem]{Example}

\newcommand{\Z}{\mathbb{Z}}
\newcommand{\N}{\mathbb{N}}
\newcommand{\Q}{\mathbb{Q}}
\newcommand{\R}{\mathbb{R}}

\newcommand{\add}{\mathord{\dagger}}
\newcommand{\key}[1]{\langle #1\rangle}
\newcommand{\mkey}[1]{{}_{*}\langle #1\rangle}
\newcommand{\coef}[1]{[x^{#1}]}
\newcommand{\mcoef}[1]{{}_{*}[x^{#1}]}
\newcommand{\mbinom}[2]{{\vphantom{\binom{#1}{#2}}}_{*}\mkern-4mu\binom{#1}{#2}}
\newcommand{\tmbinom}[2]{{\vphantom{\tbinom{#1}{#2}}}_{*}\mkern-4mu\tbinom{#1}{#2}}
\newcommand{\Sop}{\mathsf{S}}
\newcommand{\Pop}{\mathsf{P}}
\newcommand{\oeis}[1]{\href{https://oeis.org/#1}{#1}}
\newcommand{\rise}[2]{#1^{\overline{#2}}}
\newcommand{\fall}[2]{#1^{\underline{#2}}}
\newcommand{\arise}[2]{#1^{\overline{\overline{#2}}}}
\newcommand{\afall}[2]{#1^{\underline{\underline{#2}}}}
\newcommand{\rfall}[3]{{}_{#1}#2^{\underline{#3}}}
\newcommand{\rafall}[3]{{}_{#1}#2^{\underline{\underline{#3}}}}
\newcommand{\Hf}{\mathrm{Hf}}
\newcommand{\Ha}{\mathrm{Ha}}

\begin{document}
\title[A multiplicative analogue of the o.g.f.]{Recursive factorials and addtorials:\\ a multiplicative analogue of the\\ ordinary generating function}
\author{Patrick J. Burchell}
\address{University of Sussex, United Kingdom}
\email{p.j.burchell@sussex.ac.uk}
\date{3 December 2026}

\begin{abstract}
We show that the ordinary generating-function formalism has an exact multiplicative counterpart. A rational closed form $r(x)/d(x)$ acts unchanged as the exponent of a fixed base series $c_0^{x^0}c_1^{x^1}c_2^{x^2}\cdots$, with underlying sequence $c=(1,2,\tfrac34,\tfrac89,\tfrac{15}{16},\dots)$. The map $A(x)\mapsto\bigl(c_0^{x^0}c_1^{x^1}c_2^{x^2}\cdots\bigr)^{A(x)}$ is an isomorphism of $\R[[x]]$-modules from $\R[[x]]$ onto the multiplicative series with positive terms beginning with $1$. It sends the addtorial $n\add=0+1+\dots+n$ to the factorial and the recursive addtorials to the recursive factorials (including Sloane's superfactorial). We demonstrate a generalised Worpitzky identity; under the isomorphism, the Eulerian numbers appear in its exponents. The map also yields a multiplicative analogue of Pascal's triangle. Through their partial products, its shallow diagonals count the distinct realisations of Godr\`eche and Luck's random Fibonacci word. A broader combinatorial interpretation of the isomorphism remains an open question.
\end{abstract}

\maketitle

\section{Introduction}\label{sec:intro}

A question at the heart of this paper is whether the ordinary generating-function formalism has a true multiplicative counterpart, in which the closed form is preserved and the associated operations carry across systematically. We show that it does. A closed form $r(x)/d(x)$ acts, unchanged, as the exponent of a fixed multiplicative base series: every operator that convolves the ordinary generating function (o.g.f.)\ by a power series carries across homomorphically (Theorem~\ref{thm:hom}). The addtorial-to-factorial correspondence is one consequence only, but arguably the most intriguing; we begin there.

\subsection{Factorial and addtorial}\label{subsec:fa}
The factorial multiplies the first $n$ integers; the \emph{addtorial} adds them:\footnote{The sum starts at $k=0$: immaterial for finite $n$, but not under summation methods that are linear without being stable \cite{hardyDivergentSeries1973}.}
\[
n!=\prod_{k=1}^{n}k,\qquad n\add=\sum_{k=0}^{n}k .
\]
The sequence $n\add$ is the sequence of triangular numbers (\oeis{A000217}); Knuth calls it the \emph{termial}\footnote{Knuth extends the termial beyond the integers by its polynomial, noting $(\tfrac12)?=\tfrac38$. The falling addtorial gives the same continuation from within the family: $\afall nv=n\add-(n-v)\add$ (Proposition~\ref{prop:classrel}) is a polynomial in $n$ and $v$, and at $v=n$ it is $n\add$. On this continuation the minimum, $(-\tfrac12)\add=-\tfrac18$, lies on the axis of Appendix~\ref{app:reflect}. This suggests a mapping to Gauss's $\Pi$ through the factorial; deeper analysis advises caution. Further, and precisely, a continuation is fixed by its recursion only up to a $1$-periodic term $p(x)$ vanishing at the integers (a factor $e^{p(x)}$ for $\Pi$): $2$-convexity forces $p=0$ here, leaving the polynomial, as log-convexity forces it for $\Pi$ (Bohr--Mollerup \cite[pp.~149--164]{BohrMollerup1922}; see also \cite[Thm.~2.1, p.~14]{artinGammaFunction2015}); both are \cite[Thm.~1.4]{marichalGeneralizationBohrMollerups2024}, at orders $2$ and $1$. Bennett addresses a similar point \cite[pp.~74--75]{bennettNoteOperationThird1915}.} and writes $n?$ \cite[$\S$1.2.5, p.~48]{knuthArtComputerProgramming1997}.\footnote{The dagger was chosen for three reasons: it matches the exclamation mark in form and spacing; it is standard in \LaTeX; and in that position it has no prior mathematical meaning, whereas raised, as in $A^{\dagger}$, it denotes the adjoint. It is never an exponent here. Further, as a near-homophone of \emph{factorial}, the name, we hope, invites the comparison. Although we do not use Knuth's $n?$, the indexing of the family rests on his rising and falling powers \cite[$\S$2.6, pp.~47--48]{grahamConcreteMathematicsFoundation1994}, which Appendix~\ref{app:classes} extends.} We use the name \emph{addtorial} for the additive siblings of the factorial classes (Appendix~\ref{app:classes}). The recursive addtorials (Definition~\ref{def:radd}) are carried by the isomorphism onto the recursive factorials (Definition~\ref{def:rfact}; Corollary~\ref{cor:pitter}), just as, more generally, the additive ordinary generating function is carried onto its multiplicative counterpart.

The pairing was first suggested by the Paasche--Moessner sieve. Moessner \cite{moessnerBemerkungUberPotenzen1952} observed that striking out every $k$th integer and forming partial sums, repeatedly, produces the $k$th powers; Perron \cite{perron1951beweis} proved it, and Paasche \cite{paasche1953neuer,paasche1954verallgemeinerung} generalised it, in particular showing that striking at the positions of the triangular numbers produces the factorials \cite{longStrikeItOutadd1982,longNoteMoessnersProcess1986}. Read in our language, the sieve takes the addtorial as input and returns the factorial. Modern treatments include \cite{hinzeScansConvolutionsCalculational2011,kozenMoessnersTheorem2013}. The sieve is a limiting case of the broader multiplicative analogue developed here. One of its deeper structural implications is explored in Propositions~\ref{prop:general} and~\ref{prop:exchange}.

\subsection{The ordered tuple}\label{subsec:dsk}
In \cite[App.~A]{burchellGeneralisationRamanujansHeuristic2026} the author straightened the difference matrix of a polynomial sequence, with the rows aligned term by term and formed by backward differences $t_{i,j}=t_{i-1,j}-t_{i-1,j-1}$, and read along the first finite row, rather than down the leading diagonal of a forward-difference table. For the squares and the cubes, $n^2$ and $n^3$ from $n=0$,
\[
\begin{array}[b]{rrrrrrr}
0&1&4&9&16&25&\dots\\
0&1&3&5&7&9&\dots\\
0&1&2&2&2&2&\dots\\
0&1&1&0&0&0&\dots
\end{array}
\qquad
\begin{array}[b]{rrrrrrr}
0&1&8&27&64&125&\dots\\
0&1&7&19&37&61&\dots\\
0&1&6&12&18&24&\dots\\
0&1&5&6&6&6&\dots\\
0&1&4&1&0&0&\dots
\end{array}
\]
the first row of finite support is what we term the \emph{difference sequence key} (d.s.k.).\footnote{Extend a polynomial sequence bilaterally and split it between $n=-1$ and $n=0$, padding each half with zeros. Apply the backward difference operator repeatedly to produce a terminating d.s.k.\ on the left and a standard d.s.k.\ on the right. Under entrywise addition of the matrices the two keys cancel; for the squares these are $0,-1,-1$ and $0,1,1$. Hence, the difference key is what the cut leaves \cite[Ch.~4]{stanleyEnumerativeCombinatorics2012}. Its continuous counterpart is the jump formula $D^{d+1}(pH)=\sum_{k\le d}p^{(k)}(0)\,\delta^{(d-k)}$, with $H$ the unit step.} It is an ordered tuple, here $\key{0,1,1}_3$ for the squares and $\key{0,1,4,1}_4$ for the cubes, that we generalise in Section~\ref{sec:gfk}.

For the powers $n^s$ the matrix recovers the Eulerian numbers; this method is recorded in the OEIS \cite{oeis2026} under \oeis{A123125}. Counting the d.s.k.\ row from zero, the sequence found at row $s+1$, for a key of $s+1$ terms, is the \emph{midline sequence}: here the squares and the cubes themselves.\footnote{Although it looks like the polynomial power defines the midline, if the d.s.k.\ has padded zeros, as in $\key{0,1,2,0,0}_5$, then the midline sequence of that matrix is given by $\key{0,1,2}_3$. In this sense the midline is the first sequence to contain no non-functional values (see footnote~\ref{fn:nonfunc}).}

\subsection{The multiplicative analogue}\label{subsec:super}
Fix the \emph{multiplicative base sequence}
\[
c=(c_0,c_1,c_2,\dots)=\bigl(1,\,2,\,\tfrac34,\,\tfrac89,\,\tfrac{15}{16},\,\tfrac{24}{25},\dots\bigr),\qquad c_j=1-\frac1{j^2}\ \ (j\ge2).
\]
To a sequence $a=(a_n)_{n\ge0}$ with o.g.f.\ $A(x)$ we associate the sequence
\[
\Phi(a)_n=\prod_{k=0}^{n}c_{n-k}^{\,a_k}\qquad(n\ge0),
\]
its termwise form. In formal power series form it is written $\bigl(c_0^{x^0}c_1^{x^1}c_2^{x^2}\cdots\bigr)^{A(x)}$ (Definition~\ref{def:phi}), with $A(x)=\sum_{k\ge0}a_kx^k=r(x)/d(x)$. The map $\Phi$ is the multiplicative analogue of the title, and a homomorphism (Theorem~\ref{thm:hom}). Table~\ref{tab:dictionary} lists the operations it carries across.

\begin{table}[ht]
\centering
\renewcommand{\arraystretch}{1.15}
\begin{tabular}{@{}lll@{}}
\toprule
additive & multiplicative & where\\
\midrule
sum $a+b$ & product $\Phi(a)\Phi(b)$ & Theorem~\ref{thm:hom}\\
difference $a_n-a_{n-1}$ & ratio $\Phi(a)_n/\Phi(a)_{n-1}$ & Theorem~\ref{thm:hom}\\
partial sum & partial product & Theorem~\ref{thm:hom}\\
convolution by $\beta(x)$ & travelling product $\prod_i\Phi(a)_{n-i}^{\beta_i}$ & Theorem~\ref{thm:hom}\\
deconvolution (ITSC) & inverse travelling product (ITPC) & Theorem~\ref{thm:hom}\\
recursive addtorial $n\add_m$ & recursive factorial $n!_m$ & Corollary~\ref{cor:pitter}\\
multiaddtorial $n\add^{(k)}$ & multifactorial $n!^{(k)}$ & Corollary~\ref{cor:multi}\\
key $\key{1}_0$, the unit & key $\mkey{1}_0$, the unit power & Corollary~\ref{cor:base}\\
\bottomrule
\end{tabular}
\caption{The additive--multiplicative dictionary, each entry a theorem.}
\label{tab:dictionary}
\end{table}

\subsection{Results}
\begin{itemize}[leftmargin=1.5em]
\item \emph{The two families} (Section~\ref{sec:families}). Recursive addtorials and recursive factorials at every level $m\ge-1$, and their base sequences.
\item \emph{The generating function key and matrix} (Section~\ref{sec:gfk}). A general form of the d.s.k. Further, the o.g.f.\ matrix between a sequence and its key, the travelling sum convolution and its inverse, and, through the d.s.k., the generalised Worpitzky identity. The construction is extended to the multiplicative setting in Section~\ref{sec:matrix}.
\item \emph{The map $\Phi$} (Section~\ref{sec:phi}). We show that the ordinary generating-function formalism has an exact multiplicative counterpart. A rational closed form $r(x)/d(x)$ acts unchanged as the exponent of a fixed multiplicative base series, with underlying sequence $c=(1,2,\tfrac34,\tfrac89,\tfrac{15}{16},\dots)$. The resulting map sends a sequence $a$ to the products $\prod_{k=0}^{n}c_{n-k}^{\,a_k}$ and is an isomorphism of $\R[[x]]$-modules from the real sequences onto the positive real sequences beginning with $1$. It carries sums to products, convolution to a travelling product, and linear recurrences to multiplicative ones. It sends the addtorial $n\add=0+1+\dots+n$ to the factorial, the recursive addtorials to the recursive factorials, and the generalised Worpitzky identity to a multiplicative analogue in which, for powers $n^s$, the Eulerian numbers appear as exponents. The same map yields a multiplicative analogue of Pascal's triangle, whose columns are formed from successive factorial levels---the factorial, superfactorial, superduperfactorial and so on. Its integer part is the independently recorded OEIS triangle \oeis{A066121}, whose shallow-diagonal products count the realisations of a random Fibonacci word.
\item \emph{Correspondences} (Section~\ref{sec:examples}). Pairs of sequences, each already in the OEIS and defined independently of the other, that $\Phi$ maps one onto the other.
\item \emph{Appendix~\ref{app:matrices}.} Recursive triangles and matrices, additive beside multiplicative. A constructive introduction to the formalism.
\item \emph{Appendix~\ref{app:classes}.} The addtorial classes: why the levels are indexed as they are, the relations between rising and falling forms, and the falling addtorial mapped to the falling factorial (Corollary~\ref{cor:falling}).
\item \emph{Appendix~\ref{app:reflect}.} The palindromic key. It is shown that a polynomial's key is palindromic exactly when the polynomial is (anti)symmetric about $-\tfrac12$.
\item \emph{Appendix~\ref{app:fps}.} The multiplicative formal power series and a multiplicative analogue of the Maclaurin expansion for extracting its terms.
\item \emph{Appendix~\ref{app:recursion}.} The enumeration of the recursion statements of a sequence and their multiplicative counterparts under $\Phi$.
\end{itemize}

\subsection{Conventions}\label{subsec:conv}
$\N=\{0,1,2,\dots\}$. Sequences are indexed from $0$, and $a$ and its o.g.f.\ $A(x)=\sum_{n\ge0}a_nx^n$ are used interchangeably; $\coef{n}$ extracts an additive series term, and $\mcoef{n}$ a multiplicative series term (Appendix~\ref{app:fps}). The asterisk reflects the isomorphism between the two constructs whilst disambiguating them economically.

Terms with negative index are zero, and on the multiplicative side they are $1$.\footnote{The additive rule is \cite[$\S$A.1]{burchellGeneralisationRamanujansHeuristic2026}: a convolution that reaches past the first term returns zero. Its multiplicative twin is the empty product.} All bases $c_j$ are positive (Definition~\ref{def:phi}), so for complex $z$ the power $c_j^{\,z}=e^{z\log c_j}$, with the real logarithm, is single-valued; Remark~\ref{rem:branch} explains why this matters.

\section{Addtorials and recursive factorials}\label{sec:families}

\begin{definition}[recursive addtorial]\label{def:radd}
For $m\ge-1$ and $n\in\N$ let
\[
n\add_{-1}=0,1,0,0,\dots,\qquad n\add_m=\sum_{k=0}^{n}k\add_{m-1}\quad(m\ge0).
\]
\end{definition}
Thus $n\add_0=0,1,1,1,\dots$, $n\add_1=n$, $n\add_2\equiv n\add$ is the addtorial,\footnote{These are the triangular numbers. However, the triangle carries the number $3$, its vertices, while the addtorial indexing carries $2$, the degree of the polynomial, tracking the recursion rather than the shape. Appendix~\ref{subsec:levels} sets out why.} and $n\add_3,n\add_4,\dots$ are the tetrahedral and higher simplicial numbers.\footnote{Because of the importance of tracking $f(0)=0$ for the polynomials, and the nature of the homomorphism, the recursive addtorials map to the closed-form o.g.f. See Proposition~\ref{prop:levels}.} The basic addtorial carries level $2$, as the levels follow the powers: for $m\ge1$, $n\add_m$ is a polynomial in $n$ of degree $m$, for every $n\ge0$.\footnote{\label{fn:nonfunc}There is a subtler point here about the o.g.f.\ matrix: its non-functional values lie in a triangle, set by the last non-zero term of the d.s.k.\ and one place shorter in each row up. Level $0$ falls short of the constant $1$ by its zero term alone, which is a non-functional border value of the triangle.}

\begin{lemma}\label{lem:raddgf}
\textup{(i)} $\sum_{n\ge0}n\add_m\,x^n=x/(1-x)^{m+1}$ for $m\ge-1$; \textup{(ii)} $n\add_m=\binom{n+m-1}{m}$ for $m\ge1$ and $n\ge0$.
\end{lemma}
\begin{proof}
The level $-1$ is $x$, and each partial sum divides the o.g.f.\ by $1-x$. The coefficient of $x^n$ in $x(1-x)^{-m-1}$ is $\binom{n-1+m}{m}$ for $n\ge1$; at $n=0$ both sides vanish, since $\binom{m-1}{m}=0$ for $m\ge1$.
\end{proof}

\begin{definition}[recursive factorial]\label{def:rfact}
Let $0!_1=1$ and $n!_1=n$ for $n\ge1$. For $m\ge2$ let $n!_m=\prod_{k=0}^{n}k!_{m-1}$, and for $m=0,-1$ let $0!_m=1$ and $n!_m=n!_{m+1}/(n-1)!_{m+1}$ for $n\ge1$.
\end{definition}
The recursive factorials are Bottomley's multi-level factorials, recorded in the OEIS from $n=1$ as the triangle \oeis{A066121}; here the zero term $0!_m=1$ is part of the definition, as the o.g.f.\ requires. Level $2$ is the factorial, level $3$ the superfactorial (\oeis{A000178}) \cite[M2049]{sloaneEncyclopediaIntegerSequences1995a}, and level $4$ the superduperfactorial (\oeis{A055462}). Below the integers, for $n=0,1,2,\dots$, the levels are
\[
n!_0=1,\,1,\,2,\,\tfrac32,\,\tfrac43,\,\tfrac54,\dots,\qquad n!_{-1}=1,\,1,\,2,\,\tfrac34,\,\tfrac89,\,\tfrac{15}{16},\dots .
\]
Partial products move up a level and ratios of consecutive terms move down, for every $m\ge-1$; the recursion $n!_m=\prod_{k\le n}k!_{m-1}$ holds for $m\ge0$ as well, since $0!_{m-1}=1$. In one step, $n\add_m=(n-1)\add_m+n\add_{m-1}$ and $n!_m=(n-1)!_m\,n!_{m-1}$ for $m\ge0$ and $n\ge1$, as $n\add=(n-1)\add+n$ and $n!=(n-1)!\,n$.

\begin{table}[ht]
\centering
\renewcommand{\arraystretch}{1.15}
\begin{tabular}{@{}r>{$}l<{$}l>{$}l<{$}l@{}}
\toprule
$m$ & n\add_m,\ n=0,1,2,\dots & & n!_m,\ n=0,1,2,\dots & \\
\midrule
$-1$ & 0,1,0,0,0,0,\dots & & 1,1,2,\tfrac34,\tfrac89,\tfrac{15}{16},\dots & \\
$0$ & 0,1,1,1,1,1,\dots & & 1,1,2,\tfrac32,\tfrac43,\tfrac54,\dots & \\
$1$ & 0,1,2,3,4,5,\dots & \oeis{A001477} & 1,1,2,3,4,5,\dots & \oeis{A028310}\\
$2$ & 0,1,3,6,10,15,\dots & \oeis{A000217} & 1,1,2,6,24,120,\dots & \oeis{A000142}\\
$3$ & 0,1,4,10,20,35,\dots & \oeis{A000292} & 1,1,2,12,288,34560,\dots & \oeis{A000178}\\
$4$ & 0,1,5,15,35,70,\dots & \oeis{A000332} & 1,1,2,24,6912,238878720,\dots & \oeis{A055462}\\
\bottomrule
\end{tabular}
\caption{The two families from $n=0$ (\oeis{A000332} up to offset). Corollary~\ref{cor:pitter} maps each row on the left to the row on its right. One place on, the first row gives the additive base sequence $1,0,0,\dots$ and the multiplicative base sequence $c$.}
\label{tab:families}
\end{table}

\section{The generating function key}\label{sec:gfk}

Throughout this section $a$ is a sequence with a rational o.g.f.
\[
A(x)=\frac{r(x)}{d(x)},\qquad d(x)=\prod_{k=1}^{K}D_k(x)^{q_k},
\]
where $r,d\in\Q[x]$ are coprime and $d(0)=1$. Over $\mathbb{C}$,\footnote{We factor over $\mathbb C$ because only there is the matrix fully unfolded: every step removes one linear factor, and the rows and routes are counted exactly (Proposition~\ref{prop:routes}). Over $\mathbb Q$ even the Fibonacci denominator $1-x-x^2$ cannot be unfolded, and over $\mathbb R$ it unfolds only through irrational factors. Restrictions, to integer rows or real routes, are stated where a result needs them.} $d$ is a product of linear factors: the $D_k=1-\rho_kx$ are its $K$ distinct linear factors, each with constant term $1$ (the constants taken out of the factors multiply to $d(0)=1$), the factor $D_k$ occurring $q_k$ times, so that $\sum_{1\le k\le K}q_k=\deg d$.

\subsection{The key and the lattice of rows}

\begin{definition}[key relative to a series]\label{def:key}
Let $u(x)$ be a power series with $u(0)=1$. The \emph{key of $a$ relative to $u$} is the list $t_0,t_1,\dots$ of coefficients of the numerator $r(x)$ when $A$ is written over $u$, $A(x)=r(x)/u(x)$; it is written $\key{t_0,\dots,t_w}^{u}$ when $r$ is a polynomial of degree $w$, and $\key{t_0,t_1,\dots}^{u}$ otherwise, the superscript recording the denominator against which it is read. The \emph{generating function key} (g.f.k.)\ \cite[$\S$A.3]{burchellGeneralisationRamanujansHeuristic2026} is, here, the key relative to $d$ when $\deg r<\deg d$,\footnote{If $\deg r\ge\deg d$ the key is \emph{cantilevered}: it overhangs its formal length by $\deg r-\deg d+1$ terms, one for each initial term $a_0,\dots,a_{\deg r-\deg d}$ that does not follow the formula $d$ dictates for the rest of $a$ (for $d=(1-x)^l$, a polynomial in $n$).} that is, the coefficients of $r$, zeros included, the constant term among them, padded with trailing zeros to its formal length $\deg d$ (which may be omitted in writing).\footnote{If not quite forgotten: see Appendix~\ref{app:reflect}, on palindromic keys.} It is written $\key{t_0,\dots,t_w}^{D_1\cdots D_K}$. When every factor is $1-x$ the g.f.k.\ is the difference sequence key, written $\key{t_0,\dots,t_w}_l$ for $d=(1-x)^l$, with $w=l-1$.
\end{definition}

Which is to say that although a numerator can be extracted from the closed form o.g.f.\ it derives its meaning from the nature of the operations (denominator convolutions) that will be performed upon it.

\begin{definition}[o.g.f.\ matrix]\label{def:matrix}
Remove the $\deg d$ linear factors of $d$ from the denominator one at a time, in some order: this is a \emph{route}. The sequences whose o.g.f.s are reached on the way, from $r(x)/d(x)$ to $r(x)$, are its \emph{rows}, and their list is the \emph{o.g.f.\ matrix} of $a$ along the route; the top row is the midline sequence $a$, and the bottom row has o.g.f.\ $r(x)$. A row is fixed by how many copies of each $D_k$ remain in its denominator: for a multi-index $\alpha=(\alpha_1,\dots,\alpha_K)$ with $0\le\alpha\le q$, that is $0\le\alpha_k\le q_k$ for each $k$, the row $R_\alpha$ has o.g.f.
\[
R_\alpha(x)=\frac{r(x)}{\prod_{k=1}^{K}D_k(x)^{\alpha_k}} ,
\]
so that $R_q=a$; the rows form a lattice under the componentwise order of $\alpha$. The key of $R_\alpha$ relative to its own denominator is written $\key{t_0,\dots,t_w}^{D_1\cdots D_K}_{(\alpha_1)\cdots(\alpha_K)}$: the factors are fixed by $d$, the subscript places the row, and it may leave $0\le\alpha\le q$ (Section~\ref{subsec:overunder}).
\end{definition}

\begin{example}\label{ex:2fact}
Let $A(x)=1/((1+x)(1-x)^4)$, the o.g.f.\ of \oeis{A002623}, with key $\key{1}^{(1+x)(1-x)}_{(1)(4)}$.\footnote{The key gains its efficacy through its implicit forms, for instance the d.s.k.\ for the cubes becomes $\key{0,1,4,1}_4$ with $1-x$ implicit, and through its multiplicative analogue, as we'll see later, where $\key{1}_0$ becomes $\mkey{1}_0$. The key itself is flexible. Whilst the factors are fixed notions, the numbers are not. One could as well have $(-1)(0)$. See upper negation for the binomials \cite[\S5.1]{grahamConcreteMathematicsFoundation1994}.} Here $K=2$, with $D_1=1+x$ once and $D_2=1-x$ four times: five linear factors counted with repetition, and so five routes, one for each place of $1+x$ among them. Two are shown below. On the left $1+x$ is removed first; on the right it is removed last.
\[
\begin{array}{rrrrrrrrr}
1&3&7&13&22&34&50&70&\dots\\
1&4&10&20&35&56&84&120&\dots\\
1&3&6&10&15&21&28&36&\dots\\
1&2&3&4&5&6&7&8&\dots\\
1&1&1&1&1&1&1&1&\dots\\
1&0&0&0&0&0&0&0&\dots
\end{array}
\qquad
\begin{array}{rrrrrrrrr}
1&3&7&13&22&34&50&70&\dots\\
1&2&4&6&9&12&16&20&\dots\\
1&1&2&2&3&3&4&4&\dots\\
1&0&1&0&1&0&1&0&\dots\\
1&-1&1&-1&1&-1&1&-1&\dots\\
1&0&0&0&0&0&0&0&\dots
\end{array}
\]
On the left, once $1+x$ has been removed, the lower rows are the recursive addtorials shifted by one place, $(n+1)\add_m$ for $m=3,2,1,0$, above the bottom row; on the right the same factors, taken in the other order, pass through rows of alternating sign. Both routes end at the same bottom row.
\end{example}

Each step in Example~\ref{ex:2fact} multiplies the o.g.f.\ by one factor. In general a step from a row $t$ to the next row $t'$ multiplies the o.g.f.\ by a factor $D(x)=\sum_{i\ge0}\beta_ix^i$, $\beta_0\ne0$. On terms this is the \emph{travelling sum convolution} (TSC), and the reverse step, read upwards, is its inverse (ITSC), division by a power series, in the form of \cite[Lemma~4]{burchellGeneralisationRamanujansHeuristic2026}:
\begin{equation}\label{eq:tsc}
t'_n=\sum_{i=0}^{n}\beta_i\,t_{n-i},\qquad\qquad t_n=\frac{1}{\beta_0}\Bigl(t'_n-\sum_{i=1}^{n}\beta_i\,t_{n-i}\Bigr).
\end{equation}
The factors have $\beta_0=1$, as is standard in combinatorics: $D$ is then a unit in $\mathbb{C}[[x]]$ (in $\Z[[x]]$ when its coefficients are integers), and the ITSC divides by nothing. The ITSC computes every row, and in particular the input sequence, from the key and the factors alone, without a Maclaurin expansion (see Appendix~\ref{subsec:noexp}); read upwards, the matrices of Example~\ref{ex:2fact} are built in this way. A step may also apply several factors at once, for instance a conjugate pair, a factor with rational coefficients, or the whole denominator, with the same formulas.

\begin{proposition}[reversibility and route independence]\label{prop:routes}
Every step is invertible, and each row $R_\alpha$ depends only on $\alpha$, not on the route by which it is reached. In particular every route from $a$ ends at the bottom row $R_0$, every route from $R_0$ ends at $a$, and the number of distinct routes is the multinomial coefficient
\[
\binom{\deg d}{q_1,\dots,q_K}=\frac{(\deg d)!}{\prod_{1\le k\le K}q_k!} .
\]
\end{proposition}
\begin{proof}
Each $D_k$ has constant term $1$ and so is a unit in $\mathbb{C}[[x]]$; the two formulas \eqref{eq:tsc} are multiplication and division by it. Products of power series commute, so $R_\alpha$ is determined by $\alpha$. Routes are the distinct orders of the multiset of linear factors.
\end{proof}

A row depends only on its position in the lattice; which rows a route passes through, and how they look (their growth, their signs, the recursive statements they give), depends on the route. In Example~\ref{ex:2fact}, once $1+x$ has been removed on the left, the lower portion behaves by Proposition~\ref{prop:routes} as if the upper operations had never been performed: it is the matrix of the recursive addtorials.

\subsection{Over- and under-convolution by unity}\label{subsec:overunder}
Definition~\ref{def:key} does not require $u$ to divide $d$, or to be a polynomial. Multiplying numerator and denominator by the same series $v$, $A=(rv)/(dv)$, changes neither the sequence nor any row, but changes the key: relative to $dv$ the key is $rv$, which need not be coprime to the denominator (\emph{over-convolution by unity}); relative to $d/v$, when $v\mid d$, the key $r/v$ is in general non-finite (\emph{under-convolution by unity}). The matrix therefore extends beyond the key in both directions, and the same sequence has a different key against each denominator.

\begin{example}\label{ex:odd}
The odd numbers $1,3,5,\dots$ have o.g.f.\ $(1+x)/(1-x)^2$ and d.s.k.\ $\key{1,1}_2$. Over-convolution by $(1-x)/(1-x)$ gives the offset key $\key{1,0,-1}_3$, since $(1+x)/(1-x)^2=(1-x^2)/(1-x)^3$; the terms of an offset key sum to zero. Under-convolution by $(1-x)/(1-x)$ gives the non-finite inset key $\key{1,2,2,2,\dots}_1$.
\end{example}

\subsection{The generalised Worpitzky identity}
For the denominator $(1-x)^{p+1}$ the rows are partial sums of the key, and the input is a convolution of the key with an addtorial.

\begin{proposition}[GWI, cf.~{\cite[$\S$A.5, (A.17)]{burchellGeneralisationRamanujansHeuristic2026}}]\label{prop:gwi}
Let $p\ge-1$, and let $a$ have key $\key{t_0,t_1,\dots}_{p+1}$, finite or not. Then
\[
A(x)=\frac{t_0x^0+t_1x^1+t_2x^2+\cdots}{(1-x)^{p+1}},\qquad\text{that is,}\qquad a_n=\sum_{k=0}^{n}t_k\,(n-k+1)\add_p\quad(n\ge0).
\]
\end{proposition}
\begin{proof}
By Lemma~\ref{lem:raddgf}, $\sum_n(n+1)\add_p\,x^n=(1-x)^{-p-1}$, so $A(x)=t(x)\cdot(1-x)^{-p-1}$ is the convolution stated.
\end{proof}

For $p=-1$ the identity says $a_n=t_n$. For a finite key of length $w+1$ the sum stops at $\min(n,w)$, and for $n\ge w-p$ the right-hand side agrees with a polynomial in $n$. For $a_n=n^s$ and $p=s$ the key is the row of Eulerian numbers, zero included, as the OEIS records it under \oeis{A123125} and as Appendix~\ref{app:reflect} requires, and Proposition~\ref{prop:gwi} is Worpitzky's identity \cite{worpitzky1883studien}, found earlier by Li Shanlan in 1867 \cite[p.~36]{knuthArtComputerProgramming1998}. The same formula with a non-finite key $t$ relates any two rows of a matrix with denominator a power of $1-x$.

\section{The multiplicative series and the homomorphic map \texorpdfstring{$\Phi$}{Phi}}\label{sec:phi}

\begin{definition}[multiplicative analogue]\label{def:phi}
Let $c=(c_j)_{j\ge0}$ be a sequence of positive reals, the \emph{base}. For a complex sequence $a$ with o.g.f.\ $A(x)$, its \emph{multiplicative analogue}, or \emph{super-analogue}, is
\[
\Phi(a)=\bigl(c_0^{x^0}c_1^{x^1}c_2^{x^2}\cdots\bigr)^{A(x)},
\]
with $A(x)$ open, $\sum a_kx^k$, or closed, $r(x)/d(x)$, and like powers of $x$ in the exponent collected multiplicatively; $\mcoef{n}$ extracts the term attached to $x^n$, $\Phi(a)_n=\prod_{k=0}^{n}c_{n-k}^{\,a_k}$ $(n\ge0)$.
\end{definition}

The homomorphism (Theorem~\ref{thm:hom}) does not dictate a base. However, in this paper, we choose the base sequences specifically so that $\key{0,1}_{m+1}\to\mkey{0,1}_{m+1}$ maps the recursive addtorials to the recursive factorials (Corollary~\ref{cor:pitter}); Proposition~\ref{prop:forced} shows that this choice is unique for this key. From here on $c$ is the multiplicative base sequence of Section~\ref{subsec:super}, $c=1,2,\tfrac34,\tfrac89,\dots$; the results that use its values say so. Where it is set beside the additive base sequence $1,0,0,\dots$, whose image under $\Phi$ it is (Corollary~\ref{cor:base}), we write the two as ${}_{*}c$ and ${}_{+}c$.

The exponent outside the bracket distributes over it: each term $a_kx^k$ of $A(x)$ meets each factor $c_j^{x^j}$ as $c_j^{\,a_kx^{j+k}}$, the coefficient raising the base and the powers of $x$ adding as positions, as in the product of two power series. Collecting the factors attached to $x^n$ gives $\Phi(a)_n=\prod_kc_{n-k}^{\,a_k}$, the exponents meeting the bases in reverse order, as in a convolution; Appendix~\ref{app:fps} makes the rule exact. For real $a$, $\Phi(a)$ is a sequence of positive reals. The examples in this section use short keys so that the numbers stay readable; nothing depends on this.

\begin{example}\label{ex:first}
Take the super-analogue difference key $\mkey{1}_{m+1}$, first at $m=-1$, $\mkey{1}_0$. The exponent is $(1x^0)$, written $(1)$ from here on, and
\[
\bigl(c_0^{x^0}c_1^{x^1}c_2^{x^2}\cdots\bigr)^{(1)}=c_0^{x^0}c_1^{x^1}c_2^{x^2}\cdots,
\]
the multiplicative base sequence $c$, returned unchanged (Section~\ref{subsec:super}). At $m=2$, $\mkey{1}_{2+1}=\mkey{1}_3$, the exponent is $(1)/(1-x)^3$, the o.g.f.\ of $(n+1)\add_2=1,3,6,10,\dots$, and
\[
\bigl(c_0^{x^0}c_1^{x^1}c_2^{x^2}c_3^{x^3}\cdots\bigr)^{(1)/(1-x)^3}=1^{x^0}\,2^{x^1}\,6^{x^2}\,24^{x^3}\,120^{x^4}\cdots,
\]
where the powers of $x$ in the exponent mark positions and are not evaluated. For instance the term attached to $x^3$ is $c_3^{1}c_2^{3}c_1^{6}c_0^{10}=\tfrac89\cdot\bigl(\tfrac34\bigr)^3\cdot2^6\cdot1=24$, the exponents $1,3,6,10$ meeting the bases in reverse order. The image begins $1,2,6,24,120$; Corollary~\ref{cor:pitter} explains why. Each term of the key raises its own copy of the base, started at its own place; Appendix~\ref{app:matrices} sets the copies out in columns.
\end{example}

\subsection{Sums become products}\label{subsec:sums}

For a power series $\beta(x)=\sum_i\beta_ix^i$ and a sequence $T$ of positive reals, the \emph{travelling product convolution} (TPC) of $T$ by $\beta$ is
\[
\bigl(\beta\circledast T\bigr)_n=\prod_{i=0}^{n}T_{n-i}^{\,\beta_i}.
\]
In series form it is $T^{\beta(x)}$, the exponent outside the bracket acting on $T$ as it acts on $c$ in Definition~\ref{def:phi} (Appendix~\ref{app:fps}).
On streams, with no base fixed and no inverse, this operation is Hinze's $T\mathbin{\texttt{\textasciicircum\textasciicircum}}\beta$, introduced for Moessner's theorem \cite{hinzeScansConvolutionsCalculational2011}.
When $T=\Phi(a)$ and $\beta$ or $a$ is complex, the power $T_m^{\,\beta_i}$ is taken in the exponent, $\Phi(a)_m^{\,\beta_i}:=\Phi(\beta_ia)_m=\prod_kc_{m-k}^{\beta_ia_k}$; for real $\beta$ and $a$ this is the usual positive power.

\begin{theorem}[homomorphism]\label{thm:hom}
For sequences $a,b$, a scalar $\lambda$, and a power series $\beta$:
\begin{enumerate}[label=\textup{(\roman*)}]
\item $\Phi(a+b)=\Phi(a)\,\Phi(b)$ termwise, $\Phi(\lambda a)=\Phi(a)^{\lambda}$, and $\Phi(0)=1,1,1,\dots$;
\item $\Phi(\beta a)=\beta\circledast\Phi(a)$, where $\beta a$ is the sequence with o.g.f.\ $\beta(x)A(x)$;
\item in particular $\Phi$ sends the difference $(1-x)A$ to the ratio $\Phi(a)_n/\Phi(a)_{n-1}$, the partial sum $\Sop a$ to the partial product $\Pop\,\Phi(a)$, and the shift $xA$ to the shift $1,\Phi(a)_0,\Phi(a)_1,\dots$, so that a $0$ inserted on the left of $a$ becomes a $1$ on the left of $\Phi(a)$;
\item if $\beta_0\ne0$ and $b=\beta a$, then $a$ is recovered from $b$ by the \emph{inverse travelling product convolution} (ITPC)
\[
\Phi(a)_n=\Bigl[\,\Phi(b)_n\cdot\Bigl(\prod_{i=1}^{n}\Phi(a)_{n-i}^{\,\beta_i}\Bigr)^{-1}\Bigr]^{1/\beta_0}.
\]
\end{enumerate}
\end{theorem}

\begin{proof}
(i) is immediate from the definition. For (ii),
\[
\Phi(\beta a)_n=\prod_{k=0}^{n}c_{n-k}^{\sum_i\beta_ia_{k-i}}=\prod_{i=0}^{n}\Bigl(\prod_{k'=0}^{n-i}c_{n-i-k'}^{\,a_{k'}}\Bigr)^{\beta_i}=\prod_{i=0}^{n}\Phi(a)_{n-i}^{\,\beta_i},
\]
by substituting $k=k'+i$; the regrouping is exact because the powers are taken in the exponent. (iii) is (ii) with $\beta=1-x$, $\beta=(1-x)^{-1}=1+x+x^2+\cdots$ and $\beta=x$; for the last, $(x\circledast T)_0=T_0^{\,0}=1$. (iv) is (ii) solved for the $i=0$ factor, $\Phi(a)_n^{\,\beta_0}$.
\end{proof}

So everything done to a row of the o.g.f.\ matrix by the TSC and ITSC \eqref{eq:tsc} is done to its multiplicative analogue by the TPC and ITPC, factor by factor or with the whole denominator at once. The two inverses correspond position by position: the sum of the tail becomes the travelling product of the tail, the multiplier $\beta_i$ becomes the exponent $\beta_i$, subtracting the tail becomes the power $-1$ on its product, and dividing by $\beta_0$ becomes the root $1/\beta_0$. With the normalisation $\beta_0=1$ of Section~\ref{sec:gfk} the root disappears. The ITSC computes a series from its closed form without a Maclaurin expansion; on the multiplicative side an expansion exists (Appendix~\ref{app:fps}) but needs derivatives of the closed form, while the ITPC needs none: each term of an image follows from earlier terms and one term of $\Phi(b)$ (see Appendix~\ref{subsec:noexp}, where both inverses are worked side by side).

\begin{corollary}[multiplicative recurrences]\label{cor:rec}
Let $a$ satisfy a linear recurrence with constant coefficients, $\sum_{i=0}^{\deg d}d_i\,a_{n-i}=(R_0)_n$ for $n\ge0$ with $d_0=1$, that is, $A=r/d$, the bottom row $R_0$ having o.g.f.\ $r(x)$. Then
\[
\prod_{i=0}^{\deg d}\Phi(a)_{n-i}^{\,d_i}=\Phi(R_0)_n\qquad(n\ge0),
\]
and the ITPC solves it term by term.
\end{corollary}

\begin{proof}
By Theorem~\ref{thm:hom}(ii) with $\beta=d$, the recurrence operation (or operator) acts in the exponent and cancels $d$ there, $(c_0^{x^0}c_1^{x^1}c_2^{x^2}\cdots)^{r(x)/d(x)}\mapsto(c_0^{x^0}c_1^{x^1}c_2^{x^2}\cdots)^{r(x)}$, just as additively $\frac{r}{d}\,d=r$; terms of negative index are $1$.
\end{proof}

\begin{corollary}[the hidden additive base sequence]\label{cor:base}
$\bigl(c_0^{x^0}c_1^{x^1}c_2^{x^2}\cdots\bigr)^{(1)}=c$, as $(1x^0+0x^1+0x^2+\cdots)\cdot(1)=1x^0+0x^1+0x^2+\cdots$.
\end{corollary}

On the additive side the unit key $\key{1}_0$ returns the additive base sequence $1,0,0,\dots$ unchanged (the one as multiplier, the other as multiplicand); the additive base sequence is the identity for convolution, and so is hidden. Its multiplicative counterpart is $c$.

\begin{corollary}[recursive addtorial to recursive factorial]\label{cor:pitter}
For every $m\ge-1$,
\[
\bigl(c_0^{x^0}c_1^{x^1}c_2^{x^2}\cdots\bigr)^{(1)/(1-x)^{m+1}}=1!_m^{\,x^0}\,2!_m^{\,x^1}\,3!_m^{\,x^2}\cdots,
\]
equivalently
\[
\bigl(c_0^{x^0}c_1^{x^1}c_2^{x^2}\cdots\bigr)^{(0x^0+1x^1)/(1-x)^{m+1}}=0!_m^{\,x^0}\,1!_m^{\,x^1}\,2!_m^{\,x^2}\cdots;
\]
that is, $\Phi\bigl((n+1)\add_m\bigr)=(n+1)!_m$ and $\Phi\bigl(n\add_m\bigr)=n!_m$.
\end{corollary}

\begin{proof}
The exponent $1/(1-x)^{m+1}$ applies $m+1$ partial sums to $1,0,0,\dots$, giving $(n+1)\add_m$; by Theorem~\ref{thm:hom}(iii), its image applies $m+1$ partial products to $c=(n+1)!_{-1}$ (Definition~\ref{def:rfact}), giving $(n+1)!_m$ (Section~\ref{sec:families}). The second form is the first shifted by $x$, with $0!_m=1$.
\end{proof}

For $m\ge2$ the images $(n+1)!_m$ are the outputs of the Paasche--Moessner sieve with deletion positions $(n+1)\add_m$ \cite{paasche1954verallgemeinerung}; the iterated superfactorials follow in this form from \cite[Cor.~2.7]{kozenMoessnersTheorem2013}. Example~\ref{ex:2fact} under $\Phi$, along the left-hand route, reads
\[
\renewcommand{\arraystretch}{1.35}
\begin{array}{lrrrrrrr}
\Phi(\text{\oeis{A002623}}) & 1&2&6&48&720&34560&3628800\\
(n+1)!_3 & 1&2&12&288&34560&24883200&125411328000\\
(n+1)!_2 & 1&2&6&24&120&720&5040\\
(n+1)!_1 & 1&2&3&4&5&6&7\\
(n+1)!_0 & 1&2&\tfrac32&\tfrac43&\tfrac54&\tfrac65&\tfrac76\\
c=(n+1)!_{-1} & 1&2&\tfrac34&\tfrac89&\tfrac{15}{16}&\tfrac{24}{25}&\tfrac{35}{36}
\end{array}
\]
each row the TPC of the one above by the corresponding factor. Although $c=(n+1)!_{-1}$, the rows above it are recursive factorials only when the denominator is a power of $1-x$; under $1-x-x^2$ they are not (Example~\ref{ex:fib}).

\begin{proposition}[the base is forced]\label{prop:forced}
Let $m\ge-1$. If a sequence $b$ satisfies
\[
\bigl(b_0^{x^0}b_1^{x^1}b_2^{x^2}\cdots\bigr)^{(0x^0+1x^1)/(1-x)^{m+1}}
 =0!_m^{\,x^0}\,1!_m^{\,x^1}\,2!_m^{\,x^2}\cdots,
\]
then $b=c$.
\end{proposition}

\begin{proof}
The exponent is the o.g.f.\ of $n\add_m$ (Lemma~\ref{lem:raddgf}), whose terms at $n=0,1$ are $0$ and $1$. So in the term attached to $x^n$, $n\ge1$, the base $b_n$ has exponent $0$, the base $b_{n-1}$ exponent $1$, and the others are earlier: $b_{n-1}=n!_m\big/\prod_{k=2}^{n}b_{n-k}^{\,k\add_m}$. Each term determines one base, beginning with $b_0=1!_m=1$, and $c$ satisfies every one of them by Corollary~\ref{cor:pitter}.
\end{proof}

\subsection{Isomorphism}

\begin{theorem}\label{thm:inj}
$\Phi$ is injective on real sequences: if $a,b$ are real and $\Phi(a)=\Phi(b)$, then $a=b$. Explicitly, $a$ is recovered from $\Phi(a)$ by
\[
a_n=\log_2\!\Bigl(\Phi(a)_{n+1}\prod_{k=0}^{n-1}c_{n+1-k}^{-a_k}\Bigr)\qquad(n\ge0).
\]
\end{theorem}

\begin{proof}
In $\Phi(a)_{n+1}=\prod_{k=0}^{n+1}c_{n+1-k}^{a_k}$ the factor with $k=n$ is $c_1^{a_n}=2^{a_n}$ and the factor with $k=n+1$ is $c_0^{a_{n+1}}=1$; the others involve only $a_0,\dots,a_{n-1}$. For real $a_n$, $2^{a_n}$ determines $a_n$. Induct on $n$.
\end{proof}

\begin{corollary}[surjectivity]\label{cor:onto}
Every sequence of positive reals beginning with $1$ is $\Phi(a)$ for a real sequence $a$.
\end{corollary}

\begin{proof}
For a positive $T$ with $T_0=1$, the formula of Theorem~\ref{thm:inj} defines a real sequence $a$, and the same induction gives $\Phi(a)=T$.
\end{proof}

\begin{corollary}[isomorphism]\label{cor:iso}
$\Phi$ is an isomorphism from the sequences of reals onto the sequences of positive reals beginning with $1$.\footnote{This is the sequence form of the isomorphism $\exp\colon(\R,+)\to(\R_{>0},\times)$, with the base's convolution built in. Real, because for complex $a$ the factor $2^{a_n}$ fixes $a_n$ only modulo $2\pi i/\log2$ (Remark~\ref{rem:branch}); positive, because a positive base raised to real powers is positive, and the inverse takes $\log_2$; beginning with $1$, because $\Phi(a)_0=c_0^{\,a_0}=1$; in the logarithmic coordinate of Appendix~\ref{app:fps}, $\Phi$ maps $\R[[x]]$ one-to-one onto $x\R[[x]]$.}
\end{corollary}

\begin{proof}
$\Phi$ is a homomorphism (Theorem~\ref{thm:hom}), injective (Theorem~\ref{thm:inj}) and onto (Corollary~\ref{cor:onto}); by Theorem~\ref{thm:hom}(ii) it also carries the action of every real power series, $\Phi(\beta a)=\beta\circledast\Phi(a)$, so that the closed form in the exponent is preserved.
\end{proof}

Thus $\Phi$ is an isomorphism of $\R[[x]]$-modules, $\R[[x]]$ acting on the real sequences by multiplication of o.g.f.s and on the positive sequences beginning with $1$ by the TPC; that the TPC is an action there follows from Theorem~\ref{thm:hom}(i),(ii) by transport through $\Phi$.

\subsection{The generalised Worpitzky identity}

\begin{corollary}[generalised Worpitzky]\label{cor:mgwi}
Let $p\ge-1$, and let $a$ have key $\key{t_0,t_1,\dots}_{p+1}$, finite or not. Then
\[
\bigl(c_0^{x^0}c_1^{x^1}c_2^{x^2}\cdots\bigr)^{\frac{t_0x^0+t_1x^1+\cdots}{(1-x)^{p+1}}}=\Bigl(\bigl(c_0^{x^0}c_1^{x^1}c_2^{x^2}\cdots\bigr)^{\frac{(1)}{(1-x)^{p+1}}}\Bigr)^{t_0x^0+t_1x^1+\cdots},
\]
where the inner series is $1!_p^{\,x^0}\,2!_p^{\,x^1}\,3!_p^{\,x^2}\cdots$ (Corollary~\ref{cor:pitter}); that is, $\Phi(a)_n=\prod_{k=0}^{n}\bigl((n-k+1)!_p\bigr)^{t_k}$ for $n\ge0$.
\end{corollary}

\begin{proof}
By Corollary~\ref{cor:pitter}, $\bigl(c_0^{x^0}c_1^{x^1}\cdots\bigr)^{(1)/(1-x)^{p+1}}=1!_p^{\,x^0}2!_p^{\,x^1}\cdots$; raise it to the key by Theorem~\ref{thm:hom}(ii).
\end{proof}

For $p=-1$ this is Definition~\ref{def:phi}: the definition of $\Phi$ is the multiplicative GWI at the lowest level. For a finite key of length $w+1$ the product stops at $\min(n,w)$. At $p=1$ the inner series is the integers and the key is $(\Delta^2a)_k=a_k-2a_{k-1}+a_{k-2}$, with $a_{-1}=a_{-2}=0$, in general an inset key in the sense of Section~\ref{sec:gfk}:
\[
\Phi(a)_n=\prod_{k=0}^{n}(n+1-k)^{(\Delta^2a)_k}.
\]

\begin{corollary}[integer images]\label{cor:integer}
If $a$ is an integer sequence then $\Phi(a)$ is a sequence of positive rationals. If moreover $\Delta^2a\ge0$, that is $a_0\ge0$, $a_1\ge2a_0$ and the gaps $a_k-a_{k-1}$ are non-decreasing, then $\Phi(a)$ is a sequence of positive integers.
\end{corollary}

When $a$ is a sequence of non-negative integers with $\Delta^2a\ge0$, read as the positions deleted in the Paasche--Moessner sieve, Corollary~\ref{cor:mgwi} at $p=1$ and Corollary~\ref{cor:integer} give the sieve's output: this is Paasche's product formula \cite{paasche1954verallgemeinerung}, in the form of \cite[Cor.~2.7]{kozenMoessnersTheorem2013}.

\begin{corollary}[multiaddtorial to multifactorial]\label{cor:multi}
For every $k\ge1$, $\Phi\bigl((n+1)\add^{(k)}\bigr)=(n+1)!^{(k)}$ and, with $0\add^{(k)}=0$ and $0!^{(k)}=1$, $\Phi\bigl(n\add^{(k)}\bigr)=n!^{(k)}$; the classes are those of Table~\ref{tab:classes}.
\end{corollary}

\begin{proof}
$\sum_{n\ge0}(n+1)\add^{(k)}x^n=1/\bigl((1-x)^2(1-x^k)\bigr)$, so $\Delta^2$ of the sequence is $1$ at the multiples of $k$ and $0$ elsewhere. By Corollary~\ref{cor:mgwi} at $p=1$, $\Phi\bigl((n+1)\add^{(k)}\bigr)_n=(n+1)(n+1-k)(n+1-2k)\cdots=(n+1)!^{(k)}$. The o.g.f.\ of $n\add^{(k)}$ is $x$ times that of $(n+1)\add^{(k)}$, so by Theorem~\ref{thm:hom}(iii) its image is $(n+1)!^{(k)}$ shifted one place right with a $1$ in front, which is $n!^{(k)}$.
\end{proof}

So the quarter-squares one place on, $n\add^{(2)}=0,1,2,4,6,9,\dots$ (\oeis{A002620}), map to the double factorials $1,1,2,3,8,15,\dots$ (\oeis{A006882}), and $n\add^{(3)}=0,1,2,3,5,7,\dots$ (\oeis{A001840}) to the triple factorials $1,1,2,3,4,10,\dots$ (\oeis{A007661}).

\begin{example}\label{ex:cubes}
The squares $a=(n+1)^2$ have $\Delta^2a=1,2,2,2,\dots$, so $\Phi(a)_n=(n+1)\prod_{j=1}^{n}j^2=(n+1)!\,n!$, which is \oeis{A010790}. The cubes $a=(n+1)^3$ have $\Delta^2a=1,6,12,18,\dots$, and $\Phi(a)=1,2,192,11943936,2853152143441920,\dots$; in Example~\ref{ex:eulerian} the same sequence reappears as $(n+1)!_3\,(n!_3)^4\,(n-1)!_3$, with the Eulerian numbers $1,4,1$ as exponents. When $\Delta^2a$ changes sign the image is in general rational: for $(1+4x)/(1-2x+6x^2-12x^3)$, with $a=1,6,6,-12,12,168,\dots$, the image is $1,2,48,\tfrac{81}{8},\tfrac{5}{248832},\dots$.
\end{example}

\section{The super-analogue matrix}\label{sec:matrix}

Hereafter we favour \emph{super-analogue} over \emph{multiplicative analogue}, partly in the spirit of Sloane's superfactorial, but primarily for economy of expression. The examples of this section climb from the squares and cubes (Example~\ref{ex:eulerian}) to a denominator with three distinct factors and the Pascal super-analogue.

\begin{definition}[super-analogue matrix]\label{def:smatrix}
The \emph{super-analogue matrix} of $a$ along a route is the list of super-analogues $\Phi(R_\alpha)$ of the rows of its o.g.f.\ matrix (Definition~\ref{def:matrix}). The key $\key{t_0,\dots,t_w}^{D_1\cdots D_K}_{(\alpha_1)\cdots(\alpha_K)}$ of a row $R_\alpha$, read as exponents in that matrix, is written
\[
\mkey{t_0,\dots,t_w}^{D_1\cdots D_K}_{(\alpha_1)\cdots(\alpha_K)},
\]
with the same labels: the \emph{exponential key}.\footnote{For the super-analogue d.s.k., the implicit $\mkey{0,1,4,1}_4$ will often suffice, where one must show every zero up to the last non-zero value, but can drop later zeros, as in $\mkey{1,4,1}_4$ for $\mkey{1,4,1,0}_4$. Appendix~\ref{app:reflect} keeps them all, since reflection reverses the key, and Eulerian d.s.k.s are not palindromic under the formal d.s.k.\ definition.}
\end{definition}

The additive key and the exponential key are the same numbers: in one matrix they multiply the recursive addtorials, in the other they are exponents of the recursive factorials. Theorem~\ref{thm:hom} is the statement that nothing else differs.

Each step of the super-analogue matrix is therefore a TPC towards the key and an ITPC towards the input, by the same factor as the additive step, and by Proposition~\ref{prop:routes} and Corollary~\ref{cor:iso}, along a real route the matrix is reversible, independent of the route, and determined by the o.g.f.\ matrix and conversely (Remark~\ref{rem:branch}). For the factor $1-x$ the step towards the key is the ratio of consecutive terms.

\begin{corollary}[exponential difference matrix]\label{cor:expdiff}
Let $T=\Phi(a)$. For $l\ge0$, the row $l$ steps towards the key by $1-x$ is
\[
T^{(l)}_n=\prod_{k=0}^{\min(l,n)}T_{n-k}^{\,(-1)^k\binom lk},
\]
and the step back is the partial product.
\end{corollary}

\begin{proof}
Theorem~\ref{thm:hom}(ii) with $\beta=(1-x)^l=\sum_k(-1)^k\binom lk x^k$, and (iii) for the step back.
\end{proof}

The exponents are binomial coefficients, so the binomial theorem of the additive matrix reappears in the exponents.

\subsection{Eulerian exponents}

\begin{example}[squares and cubes]\label{ex:eulerian}
The squares $n^2$ have key $\key{0,1,1}_3$, and the cubes $n^3$ have key $\key{0,1,4,1}_4$, the Eulerian numbers (\oeis{A123125}), the last rows of the matrices of Section~\ref{subsec:dsk}; their super-analogues are $\mkey{0,1,1}_3$ and $\mkey{0,1,4,1}_4$. Side by side,
\[
\begin{aligned}
n^3&=n\add_3+4\,(n-1)\add_3+(n-2)\add_3,\\
\Phi\bigl(n^3\bigr)_n&=n!_3\cdot\bigl((n-1)!_3\bigr)^4\cdot(n-2)!_3=1,\,1,\,2,\,192,\,11943936,\dots,
\end{aligned}
\]
and likewise $\Phi(n^2)_n=n!_2\,(n-1)!_2=n!\,(n-1)!$. The Eulerian numbers appear as multipliers of tetrahedral numbers on one side and as exponents of superfactorials on the other. For general $s$, $\Phi\bigl(n^s\bigr)_n=\prod_k\bigl((n-k+1)!_s\bigr)^{A(s,k)}$, with $A(s,k)$ the Eulerian numbers. The cubes $(n+1)^3$, with key $\key{1,4,1}_4$ and super-analogue $\mkey{1,4,1}_4$, give the same image without its first term (Example~\ref{ex:cubes}).
\end{example}

\subsection{A general denominator}
Nothing above depends on the denominator being a power of $1-x$. The next example has a denominator with three distinct factors.

\begin{example}[three distinct factors]\label{ex:3fact}
Let $A(x)=(1+3x+2x^2)/((1-3x)(1-7x)(1+5x))$, with input $1,8,71,482,3629,\dots$; its $3!=6$ routes all end at the bottom row, with o.g.f.\ $1+3x+2x^2$: the key $\key{1,3,2}^{(1-3x)(1-7x)(1+5x)}$. Removing $1+5x$, $1-7x$ and $1-3x$ in turn gives, for $n=0,\dots,3$,
\[
\renewcommand{\arraystretch}{1.3}
\begin{array}{rrrr}
1&8&71&482\\
1&13&111&837\\
1&6&20&60\\
1&3&2&0
\end{array}
\qquad
\begin{array}{rrrr}
1&2&192&210119944214597861376\\
1&2&6144&54824341034821814889388789727232\\
1&2&48&165888\\
1&2&6&\tfrac32
\end{array}
\]
The input again has $\Delta^2a\ge0$ and an integer image; its next term has $136$ digits. The rows on the right are computed by the ITPC from the key upwards, in exact arithmetic, without expanding anything.
\end{example}

\begin{remark}[complex factors]\label{rem:branch}
Complex rows arise when a denominator such as $1-2x+2x^2$ is factorised into linear factors. On the additive side they are harmless, since convolution never branches; the question belongs to the super-analogue alone. Its bases are positive and its powers are taken in the exponent, so every row is exact. If instead the TPC is evaluated with principal complex powers, a route taken factor by factor can drop whole turns: for $x/(1-2x+2x^2)$ factorised as $(1-(1+i)x)(1-(1-i)x)$, the key row agrees with $\Phi$ up to $n=7$ and at $n=8$ differs from it by exactly $e^{2\pi}$. Deconvolving against the whole denominator, whose coefficients are integers, is exact under any convention; a conjugate pair is safe when it acts as the real quadratic it forms.\footnote{Routes through complex factors agree up to factors $e^{2\pi i m\beta}$, with $m$ counted by the unwinding number of Corless and Jeffrey \cite{corlessUnwindingNumber1996}.}
\end{remark}

\subsection{An independent construction}
The ITSC computes a sequence from its key and denominator alone; the ITPC does the same for its super-analogue, and runs equally well in reverse, from a sequence down to its key. The next example starts from a triangle recorded by Bottomley in the OEIS \cite{oeis2026}, and unfolds it just short of the base sequence ${}_{*}c$; although that must be assumed to be its source, much like $1,0,0,0,\dots$ is an asymmetric source of the additive triangle.

\begin{example}[the Pascal super-analogue]\label{ex:fib}
Column $k$ of Pascal's triangle, $\binom{n}{k}$ for $n\ge0$, has o.g.f.\ $x^k/(1-x)^{k+1}$, the level-$k$ addtorials shifted $k$ places. Its image under $\Phi$ (Corollary~\ref{cor:pitter}, Theorem~\ref{thm:hom}(iii)) defines the \emph{multiplicative binomial}
\[
\mbinom{n}{k}=(n-k+1)!_k\quad(n\ge k),\qquad \mbinom{n}{k}=1\quad(n<k),
\]
We call the triangle of $\tmbinom{n}{k}$, $0\le k\le n$, the \emph{Pascal super-analogue}:
\[
\renewcommand{\arraystretch}{1.45}
\begin{array}{rrrrrrr}
1\\
2&1\\
\tfrac32&2&1\\
\tfrac43&3&2&1\\
\tfrac54&4&6&2&1\\
\tfrac65&5&24&12&2&1\\
\tfrac76&6&120&288&24&2&1
\end{array}
\]
Column $0$ is the level $(n+1)!_0=1,2,\tfrac32,\tfrac43,\dots$, the counterpart of Pascal's column of ones. From $k=1$ we have triangle \oeis{A066121}, recorded by Bottomley. Caution must be exercised in excluding fractional columns without care however.\footnote{Extensions to more subtle ideas such as Vandermonde demand it, as does the fuller homomorphism. Intriguingly, since $\Phi$ is an isomorphism of $\R[[x]]$-modules, it applies to $f(n)$ as well as to $g(x)$: every polynomial sequence is a finite combination of Pascal's columns, and Newton's forward-difference formula $f(n)=\sum_k\Delta^kf(0)\binom{n}{k}$ carries over by Theorem~\ref{thm:hom}(i) as $\Phi(f)_n=\prod_k\tmbinom{n}{k}^{\Delta^kf(0)}$, the binomial super-analogues in place of Newton's basis, column $0$ entering whenever $f(0)\ne0$. For the cubes, $\Delta^kf(0)=0,1,6,6$ and $\Phi(n^3)_4=4\cdot6^6\cdot2^6=11943936$, as in Example~\ref{ex:eulerian}.} The triangle obeys the multiplicative Pascal rule
\[
\mbinom{n}{k}=\mbinom{n-1}{k-1}\,\mbinom{n-1}{k}\qquad(1\le k<n).
\]
It is Pascal's triangle written in the exponents of the integers: for $2\le k\le n$,
\begin{equation}\label{eq:pascalexp}
\mbinom{n}{k}=\prod_{i=1}^{n-1}i^{\binom{n-i-1}{k-2}},
\end{equation}
for instance $\tmbinom{6}{3}=288=1^4\cdot2^3\cdot3^2\cdot4^1\cdot5^0$, with exponents $4,3,2,1,0$ down a column of Pascal's triangle.\footnote{This holds by induction on $n$, since the product rule adds exponents and $\binom{n-i-1}{k-2}=\binom{n-i-2}{k-3}+\binom{n-i-2}{k-2}$; the edges $\tmbinom{n}{2}=(n-1)!$ and $\tmbinom{n}{n}=1$ agree with \eqref{eq:pascalexp}. Equation~\eqref{eq:pascalexp} has a direct combinatorial reading: whereas $\binom{n-1}{k-1}$ counts the $(k-1)$-subsets of $\{1,\dots,n-1\}$, $\tmbinom{n}{k}$ is, for $2\le k\le n$, the product of their minima, since exactly $\binom{n-i-1}{k-2}$ of them have minimum $i$; so $\tmbinom{6}{3}=288$ is the product of the minima of the ten pairs from $\{1,\dots,5\}$. Partitioning the subsets according to whether they contain $n-1$ proves the additive and the multiplicative Pascal rules by the same argument.}

Unlike Pascal's triangle, the Pascal super-analogue is not symmetric: its right edge is $1,1,1,\dots$, but its left edge is $1,2,\tfrac32,\tfrac43,\dots$, whose ratios are not $1$. Turned through $45^\circ$, both triangles are arrays of levels, $\binom{n}{k}=(n-k+1)\add_k$ and $\tmbinom{n}{k}=(n-k+1)!_k$, the second because the rule $\tmbinom{n}{k}=\tmbinom{n-1}{k-1}\,\tmbinom{n-1}{k}$ is the recursion $m!_k=m!_{k-1}\,(m-1)!_k$ with $m=n-k+1$. Extended upwards, Pascal's triangle reduces to $(n+1)\add_{-1}=1,0,0,0,\dots$ and the Pascal super-analogue to the multiplicative base sequence ${}_{*}c$; partial sums generate the one from its seed, and partial products the other.

The products along the shallow diagonals of the Pascal super-analogue, taken from column $0$, are $\Phi$ of Pascal's shallow diagonals $F_{n+1}$, each diagonal being a sum of shifted columns (Theorem~\ref{thm:hom}(i),(iii)): $1,2,\tfrac32,\tfrac83,\tfrac{15}4,\tfrac{48}5,35,\dots$. From column $1$ they are the partial products of these,
\[
D(n)=\prod_{j\ge0}\mbinom{n-j}{1+j}=1,\,2,\,3,\,8,\,30,\,288,\,10080,\,3317760,\dots\qquad(n\ge1),
\]
and, by \eqref{eq:pascalexp} and the classical identity $\sum_{j}\binom{m-j}{j}=F_{m+1}$ for the shallow diagonals of Pascal's triangle,
\[
D(n)=\prod_{i=1}^{n}i^{\,F_{n-i-1}},\qquad F_{-1}=1,\ F_0=0,\ F_1=1,\dots,
\]
that is, $D(n)=\Phi(s)_{n-1}$, with $s=1,2,4,7,12,\dots$ the partial sums of the Fibonacci numbers.\footnote{The standard bijection between the shallow diagonals of Pascal's triangle and the subsets with no two consecutive elements preserves minima, so $D(n)/n$ is the product of the minima of the non-empty such subsets of $\{1,\dots,n-2\}$.}
As a sequence, $D(n)$ is \oeis{A072042} (Cloitre), whose defining recurrence is the case of Corollary~\ref{cor:rec} with $1-x-x^2$ in place of $d$, and its Fibonacci-exponent product formula is due to Nilsson \cite[Prop.~4, $m=1$]{nilssonEntropyFamilyRandom2012},\footnote{His Proposition~4 holds for every $m\ge1$, with exponents following $1-mx-x^2$, the metallic sequences.} in whose notation $D(n)=|A_{n+1}|$; the identification with the Pascal super-analogue and with $\Phi$ is new.

The same sequence counts the distinct realisations of the random Fibonacci word of Godr\`eche and Luck \cite[$\S$5.1, (5.4)]{godrecheQuasiperiodicityRandomnessTilings1989}: their $N_L$, given by $N_0=N_1=1$, $N_2=2$ and $N_L=N_{L-2}\,(2N_{L-1}-N_{L-2}N_{L-3})$ for $L\ge3$, satisfies $N_L=D(L)$ for $L\ge1$. To solve the recursion they set $R_L=N_L/(N_{L-1}N_{L-2})=L/(L-1)$, which is the level $L!_0$: the TPC by $1-x-x^2$, applied first. Their entropy $\ln N_L=\sum_{M=2}^{L}F_{L+1-M}\ln R_M$ \cite[(5.7)]{godrecheQuasiperiodicityRandomnessTilings1989} is Theorem~\ref{thm:hom}(ii), with the Fibonacci numbers as convolver and $(n+1)!_0$ as convolvee, written additively.

The diagonals unfold by the TPC through the two factors of the denominator, or through the whole denominator at once:
\[
\renewcommand{\arraystretch}{1.3}
\begin{array}{lrrrrrrr}
D(n) & 1&2&3&8&30&288&10080\\
\text{TPC by }1-x & 1&2&\tfrac32&\tfrac83&\tfrac{15}4&\tfrac{48}5&35\\
\text{TPC by }1-x-x^2 & 1&2&\tfrac34&\tfrac89&\tfrac{15}{16}&\tfrac{24}{25}&\tfrac{35}{36}
\end{array}
\]
Godr\`eche and Luck take the factor $1-x-x^2$ first and the edge of the Pascal super-analogue takes $1-x$ first; both reach $c$ (Proposition~\ref{prop:routes}).\footnote{Proposition~\ref{prop:routes} guarantees the common end once $D(n)=\Phi(s)_{n-1}$ is known. It does not say why a count made for an entropy calculation should be a super-analogue at all. Remove the partial-sum factor $1-x$ first, and it is not at all clear why unfolding through $1-x-x^2$ should then produce this particular base sequence; a surprise that cannot easily be undone by an inductive argument.} Read upwards, the bottom row and the whole denominator give the ITPC
\[
T_n=c_n\cdot\bigl(T_{n-1}^{-2}\cdot T_{n-2}^{\,0}\cdot T_{n-3}^{\,1}\bigr)^{-1},
\]
for instance $T_6=\tfrac{35}{36}\cdot\bigl(288^{-2}\cdot30^{0}\cdot8^{1}\bigr)^{-1}=10080$; Appendix~\ref{subsec:noexp} sets this step beside its additive twin.
\end{example}

\begin{remark}\label{rem:sine}
For $j\ge2$, $c_j=1-1/j^2$ are the factors of Euler's product $\sin(\pi z)/(\pi z)=\prod_{j\ge1}(1-z^2/j^2)$ at $z=1$, where the factor for $j=1$ vanishes and the rest have product $\tfrac12$; $c_1=2$ normalises the product to unity. For general $z$ the normaliser\footnote{Albeit offset, so that $\Phi(n\add)=n!$.} is $(1-z^2)\,\Gamma(1+z)\,\Gamma(1-z)$.
\end{remark}

\section{Correspondences between OEIS entries}\label{sec:examples}

Table~\ref{tab:oeis} lists pairs of sequences, beyond the families of Table~\ref{tab:families}, in which both $a$ and $\Phi(a)$ are already in the OEIS and were defined there independently of each other.

\begin{table}[ht]
\centering
\renewcommand{\arraystretch}{1.2}
\begin{tabular}{@{}llll@{}}
\toprule
$a$ & & $\Phi(a)$ & \\
\midrule
odd numbers $1,3,5,7,\dots$ & \oeis{A005408} & oblong $1,2,6,12,20,\dots$ & \oeis{A002378}\\
squares $1,4,9,16,\dots$ & \oeis{A000290} & $n!\,(n+1)!$: $1,2,12,144,2880,\dots$ & \oeis{A010790}\\
quarter-squares $0,1,2,4,6,\dots$ & \oeis{A002620} & $n!!$: $1,1,2,3,8,15,48,\dots$ & \oeis{A006882}\\
$0,1,2,3,5,7,9,\dots$ & \oeis{A001840} & $n!!!$: $1,1,2,3,4,10,18,\dots$ & \oeis{A007661}\\
$\sum$ Fibonacci $1,2,4,7,\dots$ & \oeis{A000071} & $1,2,3,8,30,288,\dots$ & \oeis{A072042}\\
\bottomrule
\end{tabular}
\caption{Pairs of OEIS entries under $\Phi$; A-numbers up to offset; \oeis{A002378} begins with $0$.}
\label{tab:oeis}
\end{table}

The odd numbers have key $\key{1,1}_2$, so by Corollary~\ref{cor:mgwi} their image is $(n+1)!_1\,n!_1=n(n+1)$ for $n\ge1$; the squares, with key $\key{1,1}_3$, give $(n+1)!\,n!$ (Example~\ref{ex:cubes}); the next two rows are Corollary~\ref{cor:multi} with $k=2,3$; and the last is Example~\ref{ex:fib}, where the image, \oeis{A072042}, is the sequence of shallow-diagonal products of \oeis{A066121} and the number of realisations of the random Fibonacci word \cite{godrecheQuasiperiodicityRandomnessTilings1989}. Every input has $\Delta^2a\ge0$, and every image is an integer sequence.

\section{Conclusions and further directions}\label{sec:remarks}

We have determined that the ordinary generating-function formalism has a multiplicative counterpart, and it is exact. Nothing in a rational o.g.f.\ $r(x)/d(x)$ has to change. It is placed in the exponent of the multiplicative base series $c_0^{x^0}c_1^{x^1}c_2^{x^2}\cdots$, its operand. The numerator keeps its meaning as the key. A linear recurrence becomes a multiplicative one, its recurrence operation cancelling the denominator in the exponent (Corollary~\ref{cor:rec}). Critically, $\Phi$ is an isomorphism from the sequences of reals onto the sequences of positive reals beginning with $1$ (Corollary~\ref{cor:iso}): the o.g.f.\ matrix and its super-analogue determine one another. This is the central idea.

Under this one map the addtorial goes to the factorial at every level, and the multiaddtorials to the multifactorials (Corollary~\ref{cor:multi}; the nascent classes are laid out in Appendix~\ref{app:classes}). The generalised Worpitzky identity (Proposition~\ref{prop:gwi}), which writes a polynomial sequence over its key, has an exact super-analogue (Corollary~\ref{cor:mgwi}): the key raises the factorial levels, and for the powers $n^s$ the Eulerian numbers reappear as exponents. A non-negative key over $(1-x)^2$ forces an integer image (Corollary~\ref{cor:integer}). Objects built without the map fall into place. The triangle \oeis{A066121} is Pascal's triangle in the exponents. Its shallow diagonals are the super-analogue of the Fibonacci partial sums. And the number of realisations of a random Fibonacci word, which Godr\`eche and Luck needed for an entropy calculation, descends, by either route, to $c$.

\emph{Beyond convolution.} Every operation that multiplies the o.g.f.\ by a power series passes through $\Phi$ (Theorem~\ref{thm:hom}). What the rest of the o.g.f.\ toolbox becomes on the multiplicative side is open.

\emph{Recursion identities.} Each row of an o.g.f.\ matrix gives a recursive statement about the midline sequence $a$, and $\Phi$ turns each into a multiplicative one. Taken over all rows they form systems of difference equations (Appendix~\ref{app:recursion}).

\appendix
\section{Recursive triangles and matrices}\label{app:matrices}

This appendix shows the objects of Sections~\ref{sec:gfk}--\ref{sec:matrix} laid out additive beside multiplicative. Sums become products and multipliers become exponents; nothing else changes. Each additive product below is written in the order of its multiplicative twin, base first and power second. The additive product commutes; it is telling that its twin does not.

\subsection{The recursive triangle}
The recursive triangle appears in nascent form in Paasche's work \cite{paasche1954verallgemeinerung} and in Hinze's calculational proof of Moessner's theorem \cite{hinzeScansConvolutionsCalculational2011}, where, in Hinze's words, ``quite magically, factors have become exponents and sums have become products'' \cite[$\S$1]{hinzeScansConvolutionsCalculational2011}. This paper makes that sentence exact. A convolvee $t$ convolved by $\beta$ is computed row by row, $t$ running down the triangle and $\beta$ across it:
\[
\renewcommand{\arraystretch}{1.25}
\begin{array}{rcrcrcr}
t_0\beta_0\\
t_1\beta_0&+&t_0\beta_1\\
t_2\beta_0&+&t_1\beta_1&+&t_0\beta_2\\
t_3\beta_0&+&t_2\beta_1&+&t_1\beta_2&+&t_0\beta_3
\end{array}
\qquad\qquad
\begin{array}{rcrcrcr}
t_0^{\beta_0}\\
t_1^{\beta_0}&\times&t_0^{\beta_1}\\
t_2^{\beta_0}&\times&t_1^{\beta_1}&\times&t_0^{\beta_2}\\
t_3^{\beta_0}&\times&t_2^{\beta_1}&\times&t_1^{\beta_2}&\times&t_0^{\beta_3}
\end{array}
\]
On the right is the TPC. Definition~\ref{def:phi} is this triangle with convolvee $c$ and convolver $a$, $\Phi(a)=a\circledast c$; the reversed pairing of $c_{n-k}$ with $a_k$ is the reading along each row.

With the recursive addtorials as convolvee and the key as convolver, the triangle is the GWI (Proposition~\ref{prop:gwi}) on the left and its super-analogue (Corollary~\ref{cor:mgwi}) on the right. For the cubes, $\key{1,4,1}_4$ and $\mkey{1,4,1}_4$, the Eulerian numbers as multipliers and as exponents:
\[
\renewcommand{\arraystretch}{1.2}
\begin{array}{rcrcrcr}
1&=&1\cdot1\\
8&=&4\cdot1&+&1\cdot4\\
27&=&10\cdot1&+&4\cdot4&+&1\cdot1\\
64&=&20\cdot1&+&10\cdot4&+&4\cdot1
\end{array}
\qquad\qquad
\begin{array}{rcrcrcr}
1&=&1^1\\
2&=&2^1&\times&1^4\\
192&=&12^1&\times&2^4&\times&1^1\\
11943936&=&288^1&\times&12^4&\times&2^1
\end{array}
\]
The column of multiplicands (operands) on the left holds the tetrahedral numbers $(n+1)\add_3$, and the column of bases on the right the superfactorials $(n+1)!_3$; the operators, by row, carry the d.s.k.

\subsection{The compacted multiplicative base sequence}
Each term of the key raises its own copy of the base, started at its own place (on the input row the copy is of the unit fraction $1/d$); the offset is filled with zero on the left and with unity on the right. For a key $\key{t_0,t_1,t_2}^{d}$ the super-analogue of the key row is the Hadamard product of the offset copies, compacted into one row by a product down columns:
\[
\renewcommand{\arraystretch}{1.3}
\begin{array}{ccccc}
c_0^{t_0}&c_1^{t_0}&c_2^{t_0}&c_3^{t_0}&c_4^{t_0}\\
&c_0^{t_1}&c_1^{t_1}&c_2^{t_1}&c_3^{t_1}\\
&&c_0^{t_2}&c_1^{t_2}&c_2^{t_2}\\
\hline
\Phi_0&\Phi_1&\Phi_2&\Phi_3&\Phi_4
\end{array}
\]
The additive twin is their sum down columns, with ${}_{+}c=1,0,0,\dots$ in place of ${}_{*}c$, and returns $t_0,t_1,t_2,0,0$: the base is invisible.

\subsection{Grouping by bases or by powers}
One partial product above the key, the same factors can be grouped by equal bases or by equal powers:
\[
\renewcommand{\arraystretch}{1.3}\setlength{\arraycolsep}{2.5pt}
\begin{array}{rcrcrcr}
c_0^{t_0}\\
c_1^{t_0}&\times&c_0^{t_0+t_1}\\
c_2^{t_0}&\times&c_1^{t_0+t_1}&\times&c_0^{t_0+t_1+t_2}\\
c_3^{t_0}&\times&c_2^{t_0+t_1}&\times&c_1^{t_0+t_1+t_2}&\times&c_0^{t_0+t_1+t_2+t_3}
\end{array}
\;=\;
\begin{array}{rcrcrcr}
(1!_0)^{t_0}\\
(2!_0)^{t_0}&\times&(1!_0)^{t_1}\\
(3!_0)^{t_0}&\times&(2!_0)^{t_1}&\times&(1!_0)^{t_2}\\
(4!_0)^{t_0}&\times&(3!_0)^{t_1}&\times&(2!_0)^{t_2}&\times&(1!_0)^{t_3}
\end{array}
\]
On the left the exponents are the partial sums of the key, the additive row above it; on the right the bases are the partial products of $c$, the multiplicative level above it. Either grouping can be unfolded, and repeating the step gives Corollary~\ref{cor:mgwi} at every level.

\medskip
\noindent\emph{The recursive triangle, general form.} Over a power of $1-x$ the step need not be taken one level at a time. Number the rows from the key upwards, so that $R_r$ has o.g.f.\ $t(x)/(1-x)^r$ and $R_0$ is the key. Any level $m\ge-1$ can serve as the \emph{frame}: the recursive addtorials $(n-k+1)\add_m$ as multiplicands on the left, the recursive factorials $(n-k+1)!_m$ as bases on the right, with the terms of $R_r$ as multipliers and as powers.

\begin{proposition}[recursive triangle, general form]\label{prop:general}
For $r\ge0$, $m\ge-1$ and $n\ge0$,
\[
(R_{r+m+1})_n=\sum_{k=0}^{n}(n-k+1)\add_m\,(R_r)_k,\qquad
\Phi(R_{r+m+1})_n=\prod_{k=0}^{n}\bigl((n-k+1)!_m\bigr)^{(R_r)_k}.
\]
\end{proposition}

\begin{proof}
$R_{r+m+1}=(1-x)^{-(m+1)}R_r$, and $(k+1)\add_m$ is the sequence with o.g.f.\ $(1-x)^{-(m+1)}$ (Lemma~\ref{lem:raddgf}(i)). The left is that lemma; the right is Theorem~\ref{thm:hom}(ii) with $R_r$ as the power series, with Corollary~\ref{cor:pitter}.
\end{proof}

At $m=-1$ this is Definition~\ref{def:phi}, and at $r=0$ Corollary~\ref{cor:mgwi}.

\begin{proposition}[exchange]\label{prop:exchange}
For $r\ge0$, $m\ge-1$ and $n\ge0$,
\[
\Phi(R_{r+m+1})_n=\prod_{k=0}^{n}\bigl(\Phi(R_r)_k\bigr)^{(n-k+1)\add_m}.
\]
\end{proposition}

\begin{proof}
Theorem~\ref{thm:hom}(ii), with $(1-x)^{-(m+1)}$ as the power series in place of $R_r$.
\end{proof}

Intriguingly, bases and powers do not commute; the triangle does. Propositions~\ref{prop:general} and~\ref{prop:exchange} exchange the roles of base and power; they are stated for powers of $1-x$, but nothing in the identity behind them, $\lambda(\Phi(a))=A(x)\,\lambda(c)$ (Appendix~\ref{subsec:logcoord}), requires it. This is an exact realisation of Bennett's operation \cite[p.~74]{bennettNoteOperationThird1915}, $x\circ y=x^{\ln y}=y^{\ln x}$, which carries commutativity through to the exponential.

\subsection{Reading a series from its closed form}\label{subsec:noexp}
A rational closed form gives its series term by term from the coefficients of its denominator, with no Maclaurin expansion; its super-analogue does the same by the ITPC, with no derivatives, although an expansion by multiplicative derivatives also exists (Appendix~\ref{app:fps}). Take $A(x)=1/(1-2x+x^3)$, the partial sums $s=1,2,4,7,12,20,\dots$ of the Fibonacci numbers, with key $\key{1}^{1-2x+x^3}$ and image $\Phi(s)=1,2,3,8,30,288,\dots$ (Example~\ref{ex:fib}). With $\beta=1-2x+x^3$, the ITSC \eqref{eq:tsc} and the ITPC (Theorem~\ref{thm:hom}(iv)) read
\[
s_n=(R_0)_n-\bigl(-2s_{n-1}+0\,s_{n-2}+1\,s_{n-3}\bigr),\qquad
\Phi(s)_n=c_n\cdot\bigl(\Phi(s)_{n-1}^{-2}\cdot\Phi(s)_{n-2}^{\,0}\cdot\Phi(s)_{n-3}^{\,1}\bigr)^{-1},
\]
and for $n=6,7$:
\[
\renewcommand{\arraystretch}{1.4}
\begin{array}{r@{\,=\,}l@{\enspace}r@{\,=\,}l}
s_6&0-\bigl(-2\cdot20+0\cdot12+1\cdot7\bigr)=33, & \Phi(s)_6&\tfrac{35}{36}\cdot\bigl(288^{-2}\cdot30^{0}\cdot8^{1}\bigr)^{-1}=10080,\\
s_7&0-\bigl(-2\cdot33+0\cdot20+1\cdot12\bigr)=54, & \Phi(s)_7&\tfrac{48}{49}\cdot\bigl(10080^{-2}\cdot288^{0}\cdot30^{1}\bigr)^{-1}=3317760.
\end{array}
\]
Each side uses three earlier terms and one term of the bottom row $R_0=1,0,0,\dots$. The factor $1-x-x^2$ alone gives in the same way the Fibonacci numbers on the left and, on the right, their super-analogue $1,2,\tfrac32,\tfrac83,\tfrac{15}4,\tfrac{48}5,35,\dots$, by $T_n=c_n\,T_{n-1}T_{n-2}$.

\section{The addtorial classes}\label{app:classes}

The recursive addtorials and the multiaddtorials belong to a larger catalogue of additive siblings of the factorial classes. This appendix records the classes on their usual ranges, $n\ge1$, and $n\ge v$ for the falling classes; the relations that hold there; and which pairs are already correspondences under $\Phi$.

\subsection{The levels}\label{subsec:levels}
The name joins \emph{add} to the ending of \emph{factorial}. The recursive addtorial is recursive in the sense of Definition~\ref{def:radd}: each level is the sequence of partial sums of the level below, as each level of the recursive factorial is the sequence of partial products of the level below (Definition~\ref{def:rfact}). For the dagger see Section~\ref{subsec:fa}.

Rising and falling powers are written as in \cite{grahamConcreteMathematicsFoundation1994}, $\rise nv=n(n+1)\cdots(n+v-1)$ and $\fall nv=n(n-1)\cdots(n-v+1)$, and their additive siblings with a doubled bar, $\arise nv=n+(n+1)+\dots+(n+v-1)$ and $\afall nv=n+(n-1)+\dots+(n-v+1)$.

\begin{proposition}[the levels]\label{prop:levels}
For $m\ge1$ and $n\ge1$:
\begin{enumerate}[label=\textup{(\roman*)}]
\item $n\add_m$ is a polynomial in $n$ of degree $m$, with leading coefficient $1/m!$;
\item $n\add_m=\rise nm/m!=\left(\!\binom{n}{m}\!\right)$, the number of multisets of size $m$ from $n$ kinds;
\item $\sum_{n\ge0}n\add_m\,x^n=x/(1-x)^{m+1}$;
\item $\Phi(n\add_m)=n!_m$, where $n!_1=n$, $n!_2=n!$ and $n!_3$ is the superfactorial.
\end{enumerate}
\end{proposition}
\begin{proof}
By Lemma~\ref{lem:raddgf}, (iii) holds and $n\add_m=\binom{n+m-1}{m}=\rise nm/m!=\left(\!\binom{n}{m}\!\right)$, which is (ii); (i) follows from (ii). (iv) is Corollary~\ref{cor:pitter}, with the factorial levels of Definition~\ref{def:rfact} and \cite{sloaneEncyclopediaIntegerSequences1995a}.
\end{proof}

Each of (i)--(iv) fixes the level, and the four agree: the level of an addtorial is the degree of its polynomial, the exponent of the rising power, one less than the exponent of $1-x$ in its o.g.f., and the level of the factorial it maps to. The triangular numbers are therefore $n\add_2$: of degree $2$, equal to $\rise n2/2!$, with o.g.f.\ $x/(1-x)^3$ and image $n!$. Counted as the third diagonal of Pascal's triangle they would carry the index $3$, and each of (i)--(iv) would then fail. The figurate names, from Greek arithmetic, count vertices, not dimensions: the triangle has three vertices and dimension $2$. Level $-1$, on which the construction rests, has no figure at all; the construction is built on recursion, not on shape.

\subsection{The catalogue}
Table~\ref{tab:classes} pairs each factorial class with its additive sibling. The falling recursive classes carry their level as a prefixed subscript: $\rfall mnv$ and $\rafall mnv$ are the product and the sum of $v$ consecutive terms of level $m$, from $n$ downwards, so that $\rfall 1nv=\fall nv$ and $\rafall 1nv=\afall nv$.

\begin{table}[ht]
\centering
\small
\renewcommand{\arraystretch}{1.3}
\begin{tabular}{@{}l>{$}l<{$}>{$}l<{$}l@{}}
\toprule
Class & \text{multiplicative} & \text{additive} & under $\Phi$\\
\midrule
basic & n!=1\cdot2\cdots n & n\add=1+2+\dots+n & Cor.~\ref{cor:pitter}\\
recursive, $m\ge2$ & n!_m=\prod_{k=1}^{n}k!_{m-1} & n\add_m=\sum_{k=1}^{n}k\add_{m-1} & Cor.~\ref{cor:pitter}\\
multiple, $k\ge1$ & n!^{(k)}=n(n-k)(n-2k)\cdots & n\add^{(k)}=n+(n-k)+(n-2k)+\cdots & Cor.~\ref{cor:multi}\\
falling & \fall nv & \afall nv & Cor.~\ref{cor:falling}\\
falling recursive, $m$ & \rfall mnv=\prod_{k=0}^{v-1}(n-k)!_m & \rafall mnv=\sum_{k=0}^{v-1}(n-k)\add_m & Cor.~\ref{cor:falling}\\
rising & \rise nv & \arise nv & open\\
hyper, level $m\ge2$ & \Hf_m(n)=\prod_{k=1}^{n}(k!_{m-2})^{k} & \Ha_m(n)=\sum_{k=1}^{n}k\cdot k\add_{m-2} & open\\
\bottomrule
\end{tabular}
\caption{Factorial classes and their additive siblings, on their usual ranges ($n\ge1$; $n\ge v$ for the falling classes). The last column says where $\Phi$ maps the additive class onto the multiplicative one.}
\label{tab:classes}
\end{table}

\begin{proposition}\label{prop:classrel}
For $n,v\ge1$ and $m\ge2$, with $n\ge v$ in \textup{(b)} and in the second part of \textup{(e)}:
\begin{enumerate}[label=\textup{(\alph*)}]
\item $\rise nv=(n+v-1)!/(n-1)!$ and $\arise nv=(n+v-1)\add-(n-1)\add$;
\item $\fall nv=n!/(n-v)!$ and $\afall nv=n\add-(n-v)\add$;
\item $\rise nv=\fall{(n+v-1)}v$ and $\arise nv=\afall{(n+v-1)}v$;
\item $\rise 1n=\fall nn=n!$ and $\arise 1n=\afall nn=n\add$;
\item $\rise nv=v!\;n\add_v$, and $\fall nv=v!\binom nv$ with $\binom nv=(n-v+1)\add_v$;
\item $n!_m\cdot\Hf_m(n)=(n!_{m-1})^{n+1}$ and $n\add_m+\Ha_m(n)=(n+1)\,n\add_{m-1}$.
\end{enumerate}
\end{proposition}
\begin{proof}
(a)--(d) follow from the definitions. (e) is Proposition~\ref{prop:levels}(ii), with $\binom nv=\binom{(n-v+1)+v-1}{v}$ and Lemma~\ref{lem:raddgf}. For (f), two partial products and two partial sums give (Definitions~\ref{def:radd} and~\ref{def:rfact})
\[
n!_m=\prod_{k=1}^{n}(k!_{m-2})^{\,n-k+1},\qquad n\add_m=\sum_{k=1}^{n}(n-k+1)\,k\add_{m-2} ;
\]
since $(n-k+1)+k=n+1$, multiply, respectively add, termwise.
\end{proof}

In (e) the rising power is the recursive addtorial times $v!$, and the binomial coefficient is a recursive addtorial at a shifted argument. In (f) the hyper class of level $m$ is the run that builds level $m$ from level $m-2$, with the multiplier $n-k+1$ reflected to $k$; $\Ha_m(n)$ has degree $m$, the level of its partner. For $m=3$ it is the classical pair: the hyperfactorial $\prod_k k^k$ (\oeis{A002109}) and the superfactorial multiply to $(n!)^{n+1}$, and the hyperaddtorial $\sum_k k^2$ (\oeis{A000330}) and the tetrahedral numbers add to $(n+1)\,n\add$.

\subsection{The falling classes}

\begin{corollary}[falling addtorial to falling factorial]\label{cor:falling}
Let $m\ge0$ and $v\ge1$, and let $a$ be the sequence with o.g.f.\ $(1-x^v)\,x/(1-x)^{m+2}=x(1+x+\dots+x^{v-1})/(1-x)^{m+1}$. For $n\ge v$,
\[
a_n=\rafall mnv=n\add_{m+1}-(n-v)\add_{m+1},\qquad \Phi(a)_n=\rfall mnv=\frac{n!_{m+1}}{(n-v)!_{m+1}} .
\]
In particular, for $m=1$, $a_n=\afall nv$ and $\Phi(a)_n=\fall nv$.
\end{corollary}
\begin{proof}
Partial sums move up a level (Definition~\ref{def:radd}), so the sum of $v$ consecutive terms of level $m$ ending at $n$ is $n\add_{m+1}-(n-v)\add_{m+1}$ for $n\ge v$; likewise the product of $v$ consecutive terms of level $m$ is $n!_{m+1}/(n-v)!_{m+1}$ (Definition~\ref{def:rfact}). By Lemma~\ref{lem:raddgf}, $x/(1-x)^{m+2}$ is the o.g.f.\ of $n\add_{m+1}$, and multiplying by $1-x^v$ subtracts its copy shifted by $v$; this gives $a_n$ for $n\ge v$. By Theorem~\ref{thm:hom}(ii) with $\beta=1-x^v$, and Corollary~\ref{cor:pitter}, $\Phi(a)_n=n!_{m+1}\,\bigl((n-v)!_{m+1}\bigr)^{-1}$ for $n\ge v$. For $m=1$ both are Proposition~\ref{prop:classrel}(b).
\end{proof}

The second form of the o.g.f.\ is a run of $v$ ones over $(1-x)^{m+1}$: the numerator gives the span and the denominator the level. For $n\ge v$ the sequence $a$ is a polynomial in $n$ of degree $m$. So the subscript is the level twice over: the level of the $v$ terms, and, by the rule of Proposition~\ref{prop:levels}, the level of the class. The level $m+1$ appears only in the telescoped forms, as a difference and a ratio. The falling addtorial and the falling factorial are the case $m=1$, sums and products of consecutive integers.

\subsection{Open rows}
The rising classes and the hyper-classes are paired in Table~\ref{tab:classes} and related by Proposition~\ref{prop:classrel}, but neither pair is a correspondence under $\Phi$: the image of $\arise n3$, read from $n=0$, is $8$ at $n=1$, not $\rise 13=6$, and at $n=2$ the image of $\Ha_m$ is $2$, not $\Hf_m(2)=(2!_{m-2})^2=4$, at every level $m$. Whether a map of the same kind joins them, and further classes, are left to later work.

\section{Reflection of the key}\label{app:reflect}

Read relative to $(1-x)^{d+1}$, a polynomial of degree at most $d$ has a key of $d+1$ terms, zeros included: the squares $n^2$ have $\key{0,1,1}_3$ and $(n+1)^2$ has $\key{1,1,0}_3$.

\begin{proposition}\label{prop:reflect}
Let $d\ge1$, let $p$ be a polynomial of degree at most $d$, and let $\key{h_0,\dots,h_d}_{d+1}$ be the key of $p(n)$, $n\ge0$, relative to $(1-x)^{d+1}$. Then the key of $(-1)^d\,p(-1-n)$ is $\key{h_d,\dots,h_0}_{d+1}$. In particular the key is palindromic if and only if $p(-1-n)=(-1)^d\,p(n)$, that is, if and only if $p$ is symmetric about $-\tfrac12$ (antisymmetric when $d$ is odd).
\end{proposition}
\begin{proof}
By Proposition~\ref{prop:gwi}, $p(n)=\sum_{k=0}^{d}h_k\,(n-k+1)\add_d$ for $n\ge0$. As a polynomial, $(n-k+1)\add_d=\binom{n-k+d}{d}$ vanishes at $n=0,\dots,k-1$, so both sides are polynomials of degree at most $d$ that agree for every $n\ge0$, and the identity holds for all $n$. By Proposition~\ref{prop:levels}(ii) the basis elements are rising powers, and $(-y)^{\overline d}=(-1)^d\,y^{\underline d}=(-1)^d\,(y-d+1)^{\overline d}$; hence $(-1)^d\,(-n-k)\add_d=(n-(d-k)+1)\add_d$. Replacing $n$ by $-1-n$,
\[
(-1)^d\,p(-1-n)=\sum_{k=0}^{d}h_k\,(n-(d-k)+1)\add_d=\sum_{j=0}^{d}h_{d-j}\,(n-j+1)\add_d ,
\]
whose key is $\key{h_d,\dots,h_0}_{d+1}$.
\end{proof}

The mirror is at $-\tfrac12$ because the o.g.f.\ places zero among the indices: $n\mapsto-1-n$ exchanges $n\ge0$ with $n\le-1$. So $n^2$ and $(n+1)^2$, mirror images about $-\tfrac12$, have the reversed keys $\key{0,1,1}_3$ and $\key{1,1,0}_3$; the triangular numbers, symmetric about $-\tfrac12$, have the palindromic key $\key{0,1,0}_3$; and $\sum_{k\le n}k^2$, antisymmetric about $-\tfrac12$, has $\key{0,1,1,0}_4$. The Eulerian row $1,4,1$ is palindromic only with its zero omitted: the full keys of $n^3$ and $(n+1)^3$ are $\key{0,1,4,1}_4$ and $\key{1,4,1,0}_4$. The proposition is a case of the reciprocity theorem for rational generating functions \cite{stanleyCombinatorialReciprocityTheorems1974}, \cite[Ch.~4]{stanleyEnumerativeCombinatorics2012}, and in Ehrhart theory its palindromic case appears in Hibi's palindromic theorem \cite{hibiEhrhartPolynomialsConvex1991}; the proof above uses only the addtorial basis and its reciprocity.

\section{The multiplicative formal power series}\label{app:fps}

The notation $\bigl(c_0^{x^0}c_1^{x^1}c_2^{x^2}\cdots\bigr)^{A(x)}$ of Section~\ref{sec:intro} denotes a formal object. This appendix says what it is, how a term is extracted from it, and gives three routes to the terms of an image.

\subsection{The object}
A \emph{multiplicative series} is a sequence $T=(T_n)_{n\ge0}$ of positive reals, written $\prod_{n\ge0}T_n^{\,x^n}$; the powers of $x$ mark positions. Its terms are extracted by $\mcoef{n}T=T_n$, so that the zero term is $\mcoef{0}T=T_0$, as $[x^0]$ extracts the zero term of an o.g.f.\ \cite{wilfGeneratingfunctionology1994}. Multiplicative series multiply termwise, and a real power series $\beta$ acts on them by $T^{\beta(x)}:=\beta\circledast T$. In this notation $\Phi(a)=c^{A(x)}$: the closed form in the exponent is meant literally.

\subsection{The logarithmic coordinate}\label{subsec:logcoord}
Write $\lambda(T)=\sum_{n\ge0}(\log T_n)\,x^n$, with the real logarithm. Then $\lambda$ is a bijection onto $\R[[x]]$, and
\[
\lambda(TU)=\lambda(T)+\lambda(U),\qquad \lambda\bigl(T^{\beta(x)}\bigr)=\beta(x)\,\lambda(T),
\]
the second by the definition of the TPC. So the multiplicative series form a copy of $\R[[x]]$; the laws $T^{\beta+\gamma}=T^{\beta}T^{\gamma}$, $(T^{\beta})^{\gamma}=T^{\beta\gamma}$ and $(TU)^{\beta}=T^{\beta}U^{\beta}$ hold for every $T$; and a term is extracted in the ordinary way,
\[
\mcoef{n}\,T^{\beta(x)}=\exp\bigl([x^n]\,\beta(x)\lambda(T)\bigr),\qquad\text{in particular}\qquad \Phi(a)_n=\exp\bigl([x^n]\,A(x)\lambda(c)\bigr).
\]
For complex $a$ the powers are taken in the exponent, as in Section~\ref{subsec:sums}: in this coordinate $\Phi(a)$ is $A(x)\lambda(c)\in\mathbb{C}[[x]]$, the real logarithm acting only on the positive base, so no branch is chosen, and $\Phi(a)_n=\exp\bigl([x^n]A(x)\lambda(c)\bigr)$ is a nonzero complex number.
The logarithm serves here only as a check; nothing in the body depends on it.

\subsection{Extraction by derivatives}
\begin{proposition}\label{prop:mderiv}
Let $T$ be a multiplicative series such that $\lambda(T)$ converges for $|x|<\rho$, with $\rho>0$, and let $G=\exp\lambda(T)$ on $(-\rho,\rho)$, the sum of $\prod_nT_n^{\,x^n}$. Then $G(0)=T_0$ and, for every $n\ge0$,
\[
T_n=\bigl({}_*G^{(n)}(0)\bigr)^{1/n!},
\]
where ${}_*G'(x)=\lim_{h\to0}\bigl(G(x+h)/G(x)\bigr)^{1/h}$ is the multiplicative derivative \cite{grossmanNonNewtonianCalculus1972}, \cite[Def.~1]{ozyapiciFiniteProductRepresentation2016}, and ${}_*G^{(n)}$ its $n$th iterate.
\end{proposition}
\begin{proof}
${}_*G^{(n)}=\exp\bigl((\ln G)^{(n)}\bigr)$ \cite[(3)]{ozyapiciFiniteProductRepresentation2016}, and $\ln G=\lambda(T)$ has Maclaurin coefficients $\log T_n$, so $(\ln G)^{(n)}(0)=n!\,\log T_n$.
\end{proof}

For the image of a rational o.g.f.\ the hypothesis holds: $\log c_j=\log(1-j^{-2})$ is $O(j^{-2})$, so $\lambda(c)$ converges for $|x|<1$, and $A=r/d$ with $d(0)=1$ is analytic near $0$; hence $G=c^{A(x)}=\exp\bigl(A\,\lambda(c)\bigr)$ is analytic near $0$ and $\Phi(a)_n=\bigl({}_*G^{(n)}(0)\bigr)^{1/n!}$. For the squares, $A=(1+x)/(1-x)^3$, this returns $1,2,12,144,2880,\dots=(n+1)!\,n!$ (Example~\ref{ex:cubes}). So an image has a multiplicative Maclaurin expansion, but reading its terms that way needs derivatives of the closed form; the ITPC (Appendix~\ref{subsec:noexp}) needs none.

\section{Recursion statements}\label{app:recursion}

The object of this appendix is the extant set of all recursion statements of the midline sequence $a$: every difference equation it satisfies whose operator is a factor of $d$, each with its right-hand side read from the key. The o.g.f.\ matrix, centred on the g.f.k., evaluates the whole set at once: every row gives one statement, and the key gives every right-hand side.

For the row $R_\alpha$ let $e=d/\prod_k D_k^{\alpha_k}$, the factors removed on the way to it. By \eqref{eq:tsc}, with terms of negative index zero,
\[
\sum_{i\ge0}e_i\,a_{n-i}=(R_\alpha)_n\qquad(n\ge0).
\]
At $\alpha=q$ nothing has been removed and the statement is the expression in $n$ for $a$ itself; at $\alpha=0$ it is the homogeneous recursion equation of $d$, with the key on the right, which vanishes for $n>\deg r$; between them lie the non-homogeneous statements.

The statements belong to the rows, not to the routes. A route is an order of the multiset of linear factors, and there are $(\deg d)!/\prod_k q_k!$ of them (Proposition~\ref{prop:routes}); a statement is a sub-multiset, the factors removed. The count is combinatorial, not permutational:
\[
\begin{array}{lcc}
 & \text{routes} & \text{statements (over $\mathbb{C}$)}\\[2pt]
\text{one factor, $q$ times} & 1 & q+1\\
\text{$\deg d$ distinct factors} & (\deg d)! & 2^{\deg d}\\
\text{in general} & (\deg d)!/\prod_k q_k! & \prod_k(q_k+1)
\end{array}
\]
Repeated factors cost routes and leave the statements alone; each route passes through $\deg d+1$ of the statements.

\begin{lemma}[the count]\label{lem:count}
The recursion statements of $a$ correspond one to one with the factors $e$ of $d$ with $e(0)=1$, and so with the rows of the lattice; there are $\prod_k(q_k+1)$ of them. Those with rational coefficients correspond to the factors $e\in\Q[x]$: if $d=\prod_PP^{m_P}$ over the irreducible factors $P$ of $d$ in $\Q[x]$, each with $P(0)=1$, there are $\prod_P(m_P+1)$ of them.
\end{lemma}
\begin{proof}
A statement is fixed by its left-hand side, the TSC by $e$, and distinct $e$ give distinct left-hand sides; by Proposition~\ref{prop:routes} its right-hand side $R_\alpha$ depends only on $\alpha$, that is on $e$, and not on the route. Over $\mathbb{C}$ the factorisation $d=\prod_kD_k^{q_k}$ is unique once every factor has constant term $1$, so $e=\prod_kD_k^{q_k-\alpha_k}$ with $0\le\alpha\le q$, and there are $\prod_k(q_k+1)$ choices. If $e$ has rational coefficients, so has $d/e$, by division in $\Q[x]$, and unique factorisation in $\Q[x]$ gives $e=\prod_PP^{j_P}$ with $0\le j_P\le m_P$; conversely every such $e$ is rational, and so is its row $R_\alpha$, with o.g.f.\ $A\,e$.
\end{proof}

Equivalently, the rational rows are precisely those fixed by the Galois group of the splitting field of $d$ over $\Q$: the group permutes the complex linear factors, while its invariant products are exactly the products of rational irreducible factors. A conjugate pair counts twice over $\mathbb{C}$ and once over $\Q$: for $d=1-x-x^2$ there are four statements over $\mathbb{C}$ and two over $\Q$, the expression in $n$ and the homogeneous recursion equation.

Each statement carries over by Theorem~\ref{thm:hom}(ii):
\[
\prod_{i\ge0}\Phi(a)_{n-i}^{\,e_i}=\Phi(R_\alpha)_n ,
\]
for $d=(1-x)^{p+1}$ and key $\key{t_0,\dots,t_w}_{p+1}$, with $\varphi$ factors removed, the right-hand side is $\prod_k\bigl((n-k+1)!_{p-\varphi}\bigr)^{t_k}$ (Corollary~\ref{cor:mgwi}), and for complex roots Remark~\ref{rem:branch} applies. By Corollary~\ref{cor:iso}, the rational statements carry over one to one: those of $\Phi(a)$ are exactly the images of those of $a$, all $\prod_P(m_P+1)$ of them (Lemma~\ref{lem:count}), on real rows, so that no complex factor is needed.

The counts can be checked on the examples of the paper. Example~\ref{ex:2fact}, with $d=(1+x)(1-x)^4$, has $5$ routes and $2\cdot5=10$ statements; at $\alpha=(1,2)$, for instance, $a_n-2a_{n-1}+a_{n-2}=\tfrac14\bigl(2n+3+(-1)^n\bigr)$ for $n\ge0$. Example~\ref{ex:3fact}, with $d=(1-3x)(1-7x)(1+5x)$, has $3!=6$ routes and $2^3=8$ statements, among them $a_n=2a_{n-1}+35a_{n-2}+20\cdot3^{n-2}$ for $n\ge2$ and the homogeneous $a_n=5a_{n-1}+29a_{n-2}-105a_{n-3}$ for $n\ge3$.

\section*{Declarations}
\noindent\textbf{Competing interests.} The author has no competing interests to declare.

\noindent\textbf{Data availability.} An interactive web application demonstrating the recursive triangle of Appendix~\ref{app:matrices}, additive beside multiplicative, for polynomial o.g.f.\ matrices, is available as an ancillary file with the arXiv version of this paper. A command-line C++ programme, used for the exploratory computations (2014--2016) and with its own large-integer arithmetic, is available from the author on request.

\noindent\textbf{Suggested notation.} A style file of the paper's notation, from the addtorial to the binomial super-analogue, is offered as a standard for further work in this area and is available as an ancillary file with the arXiv version of this paper.

\noindent\textbf{Use of AI.} Standard computer algebra tools and Claude Opus were used to check results and perform routine calculations. Responsibility for the work rests solely with the author.

\bibliographystyle{amsplain}
\bibliography{Addtorial}

\end{document}